\documentclass[12pt,a4paper,leqno]{article}
\usepackage[T1]{fontenc}
\usepackage[polish,english]{babel}

\usepackage{amsthm,amssymb,amsmath,mathtools}

\usepackage[numbers,square]{natbib}

\usepackage{multicol}

\newcommand{\RuleCenter}[1]{%
  \noindent
  \begin{minipage}{\linewidth}
    \centering
    #1
  \end{minipage}\par
}

\newcommand{\RulePair}[2]{%
  \noindent
  \begin{minipage}[c]{0.48\linewidth}
    \centering
    #1
  \end{minipage}%
  \hfill
  \begin{minipage}[c]{0.48\linewidth}
    \centering
    #2
  \end{minipage}\par
}

\usepackage{tikz}
\usepackage{hhline}
\usepackage{float}

\usepackage[hidelinks]{hyperref}

\newtheoremstyle{styl}{}{}{}{}{\bf}{.}{ }{}
\theoremstyle{styl}
\newtheorem{tw}{Theorem}
\newtheorem{lm}[tw]{Lemma}
\newtheorem{fa}[tw]{Fact}

\newtheorem{wn}[tw]{Corollary}

\theoremstyle{definition}

\newcommand{\n}{\noindent}

\newcommand{\setfont}[2]{{\fontfamily{#1}\selectfont #2}}

\DeclareRobustCommand\proves{\mathrel{|}\joinrel\mkern-.5mu\mathrel{-}}\renewcommand{\vdash}{\proves}

\def\PAI{\textbf{PAI}}
\def\DAI{\textbf{DAI}}
\def\ED{\textbf{D}}

\def\KDAI{\textbf{K-DAI}}
\def\labKDAI{\textbf{lab-K-DAI}}
\def\labKDAIprime{\textbf{lab-K$^{\prime}$-DAI}}
\def\relKDAI{\textbf{rel-K-DAI}}

\newcommand{\Var}{\mathsf{Var}}
\newcommand{\For}{\mathsf{For}}
\newcommand{\Ex}{\mathsf{Ex}}
\newcommand{\relEx}{\mathsf{ForRel}}
\newcommand{\labEx}{\mathsf{ForLab}}
\newcommand{\Rel}{\mathsf{Rel}}
\newcommand{\Lab}{\mathsf{Lab}}

\def\M{\mathfrak{M}}

\def\RW{\textit{\setfont{antt}{R}}}

\def\A{\varphi}
\def\B{\psi}
\def\C{\chi}
\def\D{\gamma}
\def\E{\delta}
\def\F{\varepsilon}

\renewcommand{\alpha}{\mathcal{F}}
\renewcommand{\beta}{\mathcal{G}}

\def\X{\varGamma}
\def\Y{\varDelta}
\def\Z{\varPi}
\def\W{\varSigma}

\renewcommand{\Gamma}{\varGamma}
\renewcommand{\Delta}{\varDelta}
\renewcommand{\Pi}{\varPi}
\renewcommand{\Sigma}{\varSigma}

\def\nie{\mathord{\sim}}
\def\i{\text{~and~}}
\def\lub{\text{~or~}}
\def\To{\Rightarrow}

\def\Wtw{\text{~iff~}}

\def\to{\rightarrow}
\def\wtw{\leftrightarrow}

\def\wto{\sqsupset}
\def\ids{\equiv}
\def\zw{\succ}

\def\fun{\longrightarrow}

\def\var{\mathsf{var}}

\def\ev{v}
\def\iv{c}

\def\powerset{\mathcal{P}}

\usepackage[all]{xy}
\usepackage{verbatim}
\usepackage[tableaux]{prooftrees}

\usepackage{bussproofs}

\newcommand{\seq}{\Rightarrow}

\newcommand{\MK}[1]{\textcolor{blue}{#1}}

\title{Some sequent calculi for the logic of demodalised analytic implication}
\author{Mateusz Klonowski and Nicolò Zamperlin}
\date{}

\begin{document}

\maketitle


\begin{abstract}
In this article, we present three sequent calculi for the logic of demodalised analytic implication ($\DAI$), introduced in \cite{MD1972} and \cite{RE1987,RE1990}. For each calculus, we investigate cut admissibility and establish its soundness and completeness with respect to one of the semantics proposed in \cite{RE1987,RE1990}. Furthermore, using the second of these calculi, we prove the decidability of $\DAI$.

The first two calculi are formulated in languages that extend the standard language of $\DAI$ with auxiliary expressions, allowing certain components of semantics to be represented syntactically. These calculi correspond to two tableau-based approaches to $\DAI$ proposed in \cite{WC1987} (cf. \cite{TJiMK2021}) and \cite{TJiMK2022b}, respectively. The third calculus, by contrast, is purely syntactic, being formulated entirely in the language of $\DAI$, and is related to the natural deduction-style proof system presented in \cite{MK2026a} (cf. \cite{MK2026b}).

Each of the three calculi plays a distinct role in our study. The first provides a natural starting point for the study of sequent calculi for $\DAI$, as it corresponds to the first non-axiomatic proof system for this logic. The second is particularly useful in investigating the decidability of $\DAI$, since a slight modification of this calculus allows us to develop a decision procedure for sequent provability. The third represents an attempt to eliminate from the language of the sequent calculus the auxiliary expressions that explicitly represent components of the semantic structures of $\DAI$.
\end{abstract}

\bigskip

\n \textbf{Key words}: analytic implication, cut admissibility, decidability, logic $\DAI$, non-Fregean logic, proof theory, sequent calculus. 

\section{Introduction}

The logic of demodalised analytic implication is a demodalisation of 
W. T. Parry's logic of analytic implication, the logic $\PAI$ (see \cite{WTP1933,WTP1989}; cf. \cite{TF2017}). We therefore begin with a brief overview of the logic $\PAI$.

The languages of $\PAI$ and $\DAI$ contain classical negation $\neg$, classical conjunction $\wedge$, and analytic implication $\wto$. In $\PAI$, the latter is a strict analytic implication, whereas in $\DAI$, it is a non-modal analytic implication. We denote the set of propositional variables by $\Var$ and the set of formulas, defined inductively in the standard way, by $\For$. For every formula $\A$, let $\var(\A)$ denote the set of propositional variables occurring in $\A$. We sometimes use $\vee$, $\to$, and $\wtw$ to denote classical disjunction, classical implication, and classical equivalence, respectively, defined in terms of $\neg$ and $\wedge$ in the standard way. The set of all finite subsets of a given set $\X$ will be denoted by $\powerset_{\sf fin}(\X)$.

An axiomatic presentation of $\PAI$ can be found, for instance, in \cite{MD1972,KF1986}.
The implication connective of $\PAI$ allows us to define the $\mathbf{S4}$ necessity operator as follows:
\begin{flalign*}
&\Box\A:=\neg\A\wto\A.&&
\end{flalign*}

J. M. Dunn \cite{MD1972} (cf. \cite{AU1973}) demodalised Parry's logic of analytic implication by extending the axiomatic system of $\PAI$ with the following axiom schema:
\begin{flalign*}
&\A\wto(\neg\A\wto\A),&&
\end{flalign*}
which, in $\PAI$, can be identified with:
\begin{flalign*}
&\A\wto\Box\A.&&
\end{flalign*}
The resulting logic is known as $\DAI$ (cf. \cite{RE1987,RE1990}). Alternative axiomatisations were presented in \cite{RE1990} and \cite{TJiMK2024,TJiMK2022a}. The latter is more convenient for proving theorems, and we shall occasionally refer to it:

\bigskip
\n Classical fragment:
\begin{flalign}
\label{CL1}\tag{\texttt{CL1}}&\A\to(\A\wedge\A)&&\\
\label{CL2}\tag{\texttt{CL2}}&(\A\wedge\B)\to\A&&\\
\label{CL3}\tag{\texttt{CL3}}&((\A\to\B)\to(\neg(\B\wedge\C)\to\neg(\C\wedge\A)))&&\\
\label{E0negwedge}\tag{\texttt{MD}}&\frac{\A\to\B\hspace{0.5cm}\A}{\B}&&
\end{flalign}
Specific axioms and rules for $\DAI$, with $\A\zw\B:=\A\wto(\B\wto\B)$:
\begin{flalign}
&\label{Ep0}\tag{\texttt{I0}}(\A\wto\B)\wtw(\neg(\A\wedge\neg\B)\wedge(\A\zw\B))&&\\
&\label{Ep1}\tag{\texttt{I1}}\A\zw\A&&\\
&\label{Eto}\tag{\texttt{MP}}\frac{\A\wto\B\hspace{0.5cm}\A}{\B}&&\\
&\label{D1}\tag{\texttt{DAI1}}((\A\zw\B)\wedge(\B\zw\C))\to(\A\zw\C)&&\\
&\label{D2}\tag{\texttt{DAI2}}\A\zw\neg\A&&\\
&\label{D3}\tag{\texttt{DAI3}}\neg\A\zw\A&&\\
&\label{D4}\tag{\texttt{DAI4}}(\A\zw(\B\wto\C))\wtw((\A\zw\B)\wedge(\A\zw\C))&&\\
&\label{D5}\tag{\texttt{DAI5}}(\A\zw(\B\wedge\C))\wtw((\A\zw\B)\wedge(\A\zw\C)).&&    
\end{flalign}

The analytic implication $\wto$ in both logics satisfies the \textit{proscriptive principle}:
\begin{flalign*}
&\text{$\A\wto\B$ is a theorem only if $\var(\B)\subseteq\var(\A)$}.&&
\end{flalign*}
Moreover, analytic implication in both logics allows us to define Suszko's identity connective as follows (see \cite{RS1975a}):
\begin{flalign*}
&\A\ids\B:=(\A\wto\B)\wedge(\B\wto\A).&&
\end{flalign*}
Indeed, the following formulas are theorems of both $\PAI$ and $\DAI$:
\begin{flalign*}
&\A\ids\A&&\\
&(\A\ids\B)\to(\B\ids\A)&&\\
&((\A\ids\B)\wedge(\B\ids\C))\to(\A\ids\C)&&\\
&(\A\ids\B)\to(\neg\A\ids\neg\B)&&\\
&((\A_{1}\ids\B_{1})\wedge(\A_{2}\ids\B_{2}))\to((\A_{1}\ast\A_{2})\ids(\B_{1}\ast\B_{2})),&&
\end{flalign*}
\n where $\ast\in\{\wedge,\wto\}$.
However, the so-called Fregean axiom is a theorem of neither $\PAI$ nor $\DAI$:
\begin{flalign*}
&(\A\ids\B)\wtw(\A\wtw\B).&&
\end{flalign*}
Thus, both $\PAI$ and $\DAI$ can be regarded as non-Fregean logics (see \cite{JGP2025}).

The logic $\PAI$ can be characterised semantically in terms of possible-worlds semantics involving two valuations: a standard truth valuation and a second valuation that assigns an element of a join-semilattice to each formula at each world. Such a semantics was proposed in \cite{KF1986}. A \textit{model for $\PAI$} is a tuple $\langle W,R,\ev,\{\mathcal{U}_{x}\}_{x\in W},\iv\rangle$ such that: 

\begin{itemize}\itemsep=0pt
    
\item $\langle W,R,\ev\rangle$ is $\mathbf{S4}$-model, 

\item $\mathcal{U}_{x}=\langle U_{x},\vee_{x}\rangle$ is a join-semilattice,

\item $\iv\colon\For\times W\fun \bigcup_{x\in W}U_{x}$ is a (\textit{world-relative}) \textit{join content assignment}, i.e., the following conditions are satisfied:
\begin{flalign*}
&\iv(\A,x)\in U_{x},&&\\
&\iv(\A,x)=\iv(\B_{1},x)\vee_{x}\ldots\vee_{x}\iv(\B_{n},x),&&
\end{flalign*}
\text{ where $\{\B_{1},\ldots,\B_{n}\}=\var(\A)$.}

\end{itemize}

We assume the classical truth conditions for $\neg$ and $\wedge$ and the following truth condition for $\wto$:
\begin{flalign*}
\M,x\models\A\to\B\Wtw&[\forall y(R(x,y)\To(\M,y\not\models\A\lub\M,y\models\B),&&\\[0.1cm]
&\i\forall y(R(x,y)\text{ only if }\iv(\A,y)\vee_{x}\iv(\B,y)=\iv(\A,y))].&&
\end{flalign*} 

Dunn gives a semantic account of the logic $\DAI$ by means of a matrix semantics. Some other semantics for $\DAI$ were investigated by R. L. Epstein, who described $\DAI$ as a logic of content connection, calling it the dependence logic $\ED$ (cf. \cite{TJiFP2021}). His conception of content connection can be stated as follows:
\begin{flalign*}
&
\A\text{ is \textit{connected with} }\B\Wtw \text{the content of }\B\text{ is contained in the content of } \A,
&&
\end{flalign*}
where the sentential contents are represented by sets.
Moreover, Epstein assumes that logical connectives do not affect the content of sentences, since they are syncategorematic, i.e., they need other expressions to make a meaningful unit, cf. \cite{TJiFP2021}.

For logic $\DAI$, Epstein proposed two kind of models. One with a binary relation representing a content relation. And another one with a function assigning to each formula a set representing the content. The first one we call a \textit{relating model}, the second a \textit{content assignment model}; see \cite{RE1990}, cf. \cite{MK2021}.

A \textit{relating model for} $\DAI$ (a \textit{relating model}, a $\DAI$\textit{-r-model}) is an ordered pair $\M=\langle\ev,\RW\rangle$ such that:

\begin{itemize}\itemsep=0pt

\item $\ev\colon\Var\fun\{1,0\}$ is an \textit{assignment of logical values}, 

\item $\RW\subseteq\For\times \For$ is a \textit{dependence relation}, i.e., it satisfies the following conditions:
\begin{flalign*}
&\RW(\A,\A)&&\\[0.1cm]
&[\RW(\A,\B)\i\RW(\B,\C)]\text{ only if }\RW(\A,\C)&&\\
&\RW(\neg\A,\B)\Wtw\RW(\A,\B)&&\\
&\RW(\A,\neg\B)\Wtw\RW(\A,\B)&&\\
&\RW(\A,\B\wedge\C)\Wtw[\RW(\A,\B)\i\RW(\A,\C)].&&\\
&\RW(\A,\B\wto\C)\Wtw[\RW(\A,\B)\i\RW(\A,\C)].&&
\end{flalign*}

\end{itemize}

\n As above, we assume the classical truth condition for $\neg$ and $\wedge$ and the following truth condition for $\wto$:
\begin{flalign}
\notag\M\models\A\wto\B\Wtw&[\M\not\models\A\lub\M\models\B,\i\RW(\A,\B)].&&
\end{flalign}
See \cite{RE1979,RE1987,RE1990}, cf. \cite{TJ2021,TJiFP2021,MK2021}.

A \textit{content assignment model for} $\DAI$ (a \textit{content assignment model}, a $\DAI$\textit{-ca-model}) is a triple $\M=\langle\ev,U,\iv\rangle$ such that 

\begin{itemize}\itemsep=0pt

\item $\ev\colon\Var\fun\{1,0\}$ is an \textit{assignment of logical values}, 

\item $U$ is a set called the \textit{universe of content},

\item $\iv\colon\For\fun \powerset(U)$ is a \textit{union content assignment} (a \textit{union set assignment}), i.e., the following condition is satisfied:
\begin{flalign*}
&\iv(\A)=\iv(\A_{1})\cup\ldots\cup\iv(\A_{n}),&&
\end{flalign*}
where $\{\A_{1},\ldots,\A_{n}\}=\var(\A)$. 

\end{itemize}

\n As above, we assume the classical truth conditions for $\neg$ and $\wedge$ and the following truth condition for $\wto$:
\begin{flalign*}
\M\models\A\wto\B\Wtw&[\M\not\models\A\lub\M\models\B,\i\iv(\B)\subseteq\iv(\A)].&&
\end{flalign*}
See \cite{RE1979,RE1987,RE1990}, cf. \cite{KF1986,MN2002,MN2008,NZ2025}.

Epstein’s content assignment models can be regarded as a special case of reduced Fine models; conversely, Fine’s models can be regarded as generalised Epstein models relativised to possible worlds.\footnote{Here is a historical comment from Epstein
\cite[130--131]{RE1990}:

\begin{quote}
I first presented Dependence Logic \textnormal{[another name for $\DAI$, authors]} in a preprint in 1978. I was stimulated to do so
by conversations I'd had with Niels Egmont Christensen the previous summer. [...]

I later realized that I'd been influenced by a brief conversation I'd had with
Michael Dunn that summer. He had taken a system which Parry, 1933, devised to axiomatize analytic implication and modified it slightly, presenting semantics for the modification in Dunn, 1972. 
In the last section of that paper Dunn reports that
R. K. Meyer had noted that the set-assignment semantics of what I have since called
Dependence Logic are complete for Dunn's axiom system. So Dunn's logic and
mine are equivalent. [...]

K. Fine, 1979 \textnormal{[this is the article from 1986, but it first appeared in the 1979 conference proceedings, authors]}, has also discussed Parry's system and his intuitions seem
similar to mine.  
\end{quote}
} Generalised Epstein models---that is, Fine models reduced to a single world---were analysed also in \cite{MN2002,MN2008,NZ2025}.

The proof-theoretic study of $\DAI$ and related logics dates back to the 1980s. Although axiomatic systems for these logics were already introduced by Dunn, Epstein, Urquhart, and Fine, subsequent research explored alternative proof-theoretic approaches. In 1987, W. A. Carnielli \cite{WC1987} developed tableau systems for $\DAI$ and related logics. In 1991, L. Fari$\tilde{\text{n}}$as del Cerro and V. Lugardon \cite{LCiVL1991} (cf. \cite{LCiVL1997}) introduced sequent calculi for certain modifications of $\DAI$, but not for this logic itself. 

Another line of research was pursued by F. Paoli, who investigated algebraic and proof-theoretic aspects of $\DAI$ and related logics and their FDE-fragments. In \cite{FP1993}, he studied the FDE-fragment of Epstein's logic $\mathbf{S}$ from algebraic, matrix-theoretic, and axiomatic perspectives. He subsequently extended this investigation to FDE-fragments of other logics, including $\DAI$, and examined tableau systems for these fragments \cite{FP2007}. More recently, D. Szmuc \cite{DS2021} presented a sequent calculus for the FDE-fragment of $\DAI$.

In 2022, T. Jarmużek and M. Klonowski \cite{TJiMK2022b} proposed an alternative approach to tableau systems for $\DAI$ and related logics. Unlike Carnielli's approach \cite{WC1987}, their construction did not rely on functional completeness or an axiomatic characterisation of these logics. Jarmużek and Klonowski also investigated the axiomatisation of $\DAI$ and related logics, developing a method for obtaining sound and complete axiomatic systems for classes of relating models characterised by various relational properties \cite{TJiMK2022a,TJiMK2024}. Most recently, M. Klonowski introduced natural deduction-style proof systems for $\DAI$ \cite{MK2026a,MK2026b}. In \cite{FAGiAI2026}, yet another natural deduction system was proposed for a different logic related to $\DAI$, namely a modal logic that takes into account content relatedness between sentences.

Despite these developments, the problem of providing sequent calculi for the full logic \(\DAI\) remains open. The present paper addresses this problem by introducing three such calculi.

\section{Sequent Calculi}

Here we present three sequent calculi for $\DAI$. Each has its strengths and each provides peculiar insights about $\DAI$. The three systems will be expressed using sequents of the form $\X\seq\Y$, with $\X,\Y$ finite sets of expressions. In two of these systems we are going to expand the language with special syntactic atoms, whose intended meaning is to express either the content of a formula or the content relation between formulas.

The underlying semantics for each system is going to be the class of relating models or the class of content assignment models. For a model $\M$, we say that a sequent $\X\seq\Y$ is \textit{satisfied} in $\M$ (denoted as $\M\models\X\seq\Y$) iff whenever $\M\models\alpha$ for every $\alpha\in\X$, there exists some $\beta\in\Y$ such that $\M\models\beta$. We say that a sequent $\X\seq\Y$ is \textit{valid} in $\DAI$ (denoted as $\X\models_{\DAI}\Y$) iff $\X\seq\Y$ is satisfied in every model from a given class. 

Depending on the system, we may have to add semantic clauses to evaluate the newly introduced expressions.

\subsection{Approach 1: System $\relKDAI$}\label{sub:relKDAI}

The first system of sequent calculus we present is inspired by Carnielli's tableaux system for $\DAI$ (see \cite{WC1987}; cf. \cite{TJiMK2021}). As such, we expand the set of formulas in the following way: define $\Rel=\{(\varphi,\psi):\varphi,\psi\in\For\}$. The intuitive reading of $(\varphi,\psi)$ is ``the content of $\psi$ is included in that of $\varphi$''. The calculus $\relKDAI$ manipulates the formulas from $\relEx=\For\cup\Rel$. Notice that $\Rel$ consists only of pairs of formulas each belonging to $\For$, no nesting of pairs is allowed. The new pairs ($\A,\B$) are evaluated in the following way: for a relating model $\M=\langle\ev,\RW\rangle$, $\M\models(\A,\B)\Wtw\RW(\A,\B)$. 

The complexity of formulas belonging to $\For$ is defined in the standard way, while for $(\A,\B)\in\Rel$ its complexity is the maximum of the complexities of $\A$ and $\B$. Similarly, we define the set of variables occurring in a pair as $\var((\A,\B)):=\var(\A)\cup\var(\B)$.

We use the following notational conventions for metavariables: lowercase Greek letters $\A,\B,\ldots$ stand for elements of $\For$, while $\alpha,\beta,\ldots$ stand for elements of $\relEx$ and uppercase Greek letters $\X,\Y,\ldots$ stand for subsets of $\relEx$.

We start by considering the weaker system $\relKDAI^-$, a calculus with no cut rule. 

{\small

\RulePair{%
\begin{prooftree}
\AxiomC{}
\noLine
\UnaryInfC{(\texttt{Ax}) $\alpha,\X\seq\Y,\alpha$,}
\end{prooftree}
}
{%
\begin{prooftree}
\AxiomC{}
\noLine
\UnaryInfC{($\seq\texttt{Ref}$) $\X\seq\Y,(\A,\A)$}
\end{prooftree}
}
	
\bigskip
	
\RuleCenter{%
\begin{prooftree}
\AxiomC{$(\A,\C),\X \seq \Y$}
\LeftLabel{($\texttt{Tra}\seq$)}
\UnaryInfC{$(\A,\B),(\B,\C),\X \seq \Y$}
\end{prooftree}
}
	
\bigskip
	
\RulePair{%
\begin{prooftree}
\AxiomC{$\X \seq \Y,\A$}
\LeftLabel{($\neg\!\seq$)}
\UnaryInfC{$\neg\A,\X \seq \Y$}
\end{prooftree}
}{%
\begin{prooftree}
\AxiomC{$\A,\X \seq \Y$}
\LeftLabel{($\seq\!\neg$)}
\UnaryInfC{$\X \seq \Y,\neg\A$}
\end{prooftree}
}
	
\bigskip
	
\RulePair{%
\begin{prooftree}
\AxiomC{$\A,\B,\X \seq \Y$}
\LeftLabel{($\wedge\!\seq $)}
\UnaryInfC{$\A\wedge\B,\X \seq \Y$}
\end{prooftree}
}{%
\begin{prooftree}
\AxiomC{$\X \seq \Y,\A$}
\AxiomC{$\X \seq \Y,\B$}
\LeftLabel{($\seq\!\wedge$)}
\BinaryInfC{$\X \seq \Y,\A\wedge\B$}
\end{prooftree}
}
	
\bigskip
	
\RuleCenter{%
\begin{prooftree}
\AxiomC{${(\A,\B)},\X \seq \Y,\A$}
\AxiomC{$\B,{(\A,\B)},\X \seq \Y$}
\LeftLabel{($\wto\,\seq$)}
\BinaryInfC{$\A\wto\B,\X \seq \Y$}
\end{prooftree}
}
	
\bigskip
	
\RuleCenter
{%
\begin{prooftree}
\AxiomC{$\A,\X \seq \Y,\B$}
\AxiomC{$\X \seq \Y,{(\A,\B)}$}
\LeftLabel{($\seq\,\wto$)}
\BinaryInfC{$\X \seq \Y,\A\wto\B$}
\end{prooftree}
}
	
\bigskip
	
\RulePair{%
\begin{prooftree}
\AxiomC{${(\A,\B)},\X \seq \Y$}
\LeftLabel{($\neg\texttt{rel}\seq$)}
\UnaryInfC{${(\neg\A,\B)},\X\seq \Y$}
\end{prooftree}
}{%
\begin{prooftree}
\AxiomC{$\X \seq \Y,(\A,\B)$}
\LeftLabel{($\seq\neg{\texttt{rel}}$)}
\UnaryInfC{$\X\seq \Y,{(\neg\A,\B)}$}
\end{prooftree}
}
	
\bigskip
	
\RulePair{%
\begin{prooftree}
\AxiomC{${(\A,\B)},\X \seq \Y$}
\LeftLabel{($\texttt{rel}\neg\seq$)}
\UnaryInfC{${(\A,\neg\B)},\X\seq \Y$}
\end{prooftree}
}{%
\begin{prooftree}
\AxiomC{$\X \seq \Y,(\A,\B)$}
\LeftLabel{($\seq\texttt{rel}\neg$)}
\UnaryInfC{$\X\seq \Y,{(\A,\neg\B)}$}
\end{prooftree}
}
	
\bigskip
	
\RuleCenter{%
\begin{prooftree}
\AxiomC{$\X \seq \Y,{(\A,\C)},{(\B,\C)}$}
\LeftLabel{($\seq{\ast\texttt{rel}}$)}
\UnaryInfC{$\X \seq \Y,{(\A\ast\B,\C)}$}
\end{prooftree}
}
	
\bigskip
	
\RulePair{%
\begin{prooftree}
\AxiomC{${(\A,\B)},{(\A,\C)},\X \seq \Y$}
\LeftLabel{($\texttt{rel}\ast\seq$)}
\UnaryInfC{${(\A,\B\ast\C)},\X \seq \Y$}
\end{prooftree}
}
{%
\begin{prooftree}
\def\defaultHypSeparation{\hskip 0pt}
\AxiomC{$\X \seq \Y,{(\A,\B)}$}
\AxiomC{$\X \seq \Y,{(\A,\C)}$}
\LeftLabel{\hspace{-0.4cm}($\seq\texttt{rel}\ast$)}
\BinaryInfC{$\X \seq \Y,{(\A,\B\ast\C)}$}
\end{prooftree}
}
	
\bigskip
	
\begin{center}
where $\ast\in\{\wedge,\wto\}$
\end{center}
	
}

As we can see, the calculus has a standard axiom and standard rules for negation and conjunction. The left- and right-introduction rules for analytic implication are modifications of the corresponding standard rules. The left-introduction rule requires a pair of formulas to occur in the antecedents of its premises, whereas the right-introduction rule has two premises and requires a pair of formulas to occur in the succedent of the second premise.

In addition, the calculus contains rules for pairs of formulas that correspond to the conditions defining the dependence relation. The exception is the rule ($\seq\!\ast\texttt{rel}$), which does not correspond to any of the primitive conditions but rather to a condition derivable from them. Nevertheless, this rule is necessary: without it, we could not derive, for example, the formula $(\A\wto\B)\wto(\neg\A\vee\B)$.

$\relKDAI^-$ is a helpful starting point but an inadequate system for our goal, the reason is that it is not complete with respect to the semantics of relating models for $\DAI$. Consider the valid sequent $\seq(({q}\wedge{r})\wto p)\wto(({r}\wedge{q})\wto p)$. Observe that it has no proof in $\relKDAI^-$. Let $\mathcal{D}$ be the following derivation:

\begin{prooftree}
\def\defaultHypSeparation{\hskip 4pt}
\AxiomC{\vdots}
	\noLine
	\UnaryInfC{$({q}\wedge{r},p)\seq ({r}\wedge{q},p),{q}\wedge{r}$}
	\AxiomC{\vdots}
	\noLine
	\UnaryInfC{$p,({q}\wedge{r},p)\seq ({r}\wedge{q},p)$}
    \LeftLabel{{($\wto\,\seq$)}}
	\BinaryInfC{$({q}\wedge{r})\wto p\seq(r\wedge q,p)$}
\end{prooftree}

\n Then consider the following derivation:

\begin{prooftree}
\def\defaultHypSeparation{\hskip 4pt}
	\AxiomC{\vdots}
	\noLine
	\UnaryInfC{$({q}\wedge{r})\wto p,r\wedge q\seq p$}
	\AxiomC{$\mathcal{D}$}
    \LeftLabel{{($\seq\,\wto$)}}
	\BinaryInfC{$({q}\wedge{r})\wto p\seq({r}\wedge{q})\wto p$}
	\AxiomC{\vdots}
	\noLine
	\UnaryInfC{$\seq(({q}\wedge{r})\wto p,({r}\wedge{q})\wto p)$}
    \LeftLabel{{($\seq\,\wto$)}}
	\BinaryInfC{$\seq(({q}\wedge{r})\wto p)\wto(({r}\wedge{q})\wto p)$}
\end{prooftree}

\n While the branches on the sides end in axiomatic nodes, it is easy to check that any combination of rules applied to the central branches never ends in an axiom. To solve this, we can strengthen the system with the cut rule
\begin{prooftree}
	\AxiomC{$\X\seq\Y,\alpha$}
	\AxiomC{$\alpha,\Z\seq\W$}
	\LeftLabel{(\texttt{Cut})}
	\BinaryInfC{$\X,\Z\seq\Y,\W$}
\end{prooftree}
where $\alpha\in\Ex$. With such rule the problematic nodes can be derived as follows:

\begin{prooftree}
\def\defaultHypSeparation{\hskip 3pt}
\scriptsize
	\AxiomC{$\seq({r},{q}),({q},{q})$}
    \LeftLabel{($\seq\!\wedge\,\texttt{rel}$)}
	\UnaryInfC{$\seq({r}\wedge{q},{q})$}    
	\AxiomC{$\seq({r},{r}),({q},{r})$}
    \LeftLabel{($\seq\!\wedge\,\texttt{rel}$)}
	\UnaryInfC{$\seq({r}\wedge{q},{r})$}
    \LeftLabel{($\seq\!\texttt{rel}\,\wedge$)}
	\BinaryInfC{$\seq({r}\wedge{q},{q}\wedge{r})$}
	\AxiomC{$({r}\wedge{q},p)\seq({r}\wedge{q},p),{q}\wedge{r}$}
    \LeftLabel{($\texttt{Tra}\seq$)}
	\UnaryInfC{$({r}\wedge{q},{q}\wedge{r}),({q}\wedge{r},p)\seq({r}\wedge{q},p),{q}\wedge{r}$}
    \LeftLabel{($\texttt{Cut}$)}
	\BinaryInfC{$({q}\wedge{r},p)\seq ({r}\wedge{q},p),{q}\wedge{r}$}
\end{prooftree}

\begin{prooftree}
\def\defaultHypSeparation{\hskip 3pt}
\scriptsize
	\AxiomC{$p\seq({r},{q}),({q},{q})$}
    \LeftLabel{($\seq\!\wedge\,\texttt{rel}$)}
	\UnaryInfC{$p\seq({r}\wedge{q},{q})$}    
	\AxiomC{$p\seq({r},{r}),({q},{r})$}
    \LeftLabel{($\seq\!\wedge\,\texttt{rel}$)}
	\UnaryInfC{$p\seq({r}\wedge{q},{r})$}
    \LeftLabel{($\seq\texttt{rel}\,\wedge$)}
	\BinaryInfC{$p\seq({r}\wedge{q},{q}\wedge{r})$}
	\AxiomC{$({q}\wedge{r},p)\seq({r}\wedge{q},p)$}
    \LeftLabel{($\texttt{Tra}\seq$)}
	\UnaryInfC{$({r}\wedge{q},{q}\wedge{r}),({q}\wedge{r},p)\seq({r}\wedge{q},p)$}
    \LeftLabel{($\texttt{Cut}$)}
	\BinaryInfC{$p,({q}\wedge{r},p)\seq ({r}\wedge{q},p)$}
\end{prooftree}

As a consequence cut is not admissible in $\relKDAI^-$.

In order to achieve completeness we do not need to require the full cut rule (\texttt{Cut-rel}), it is enough to take a restricted cut as primitive:
\begin{prooftree}
	\AxiomC{$\X\seq\Y,(\A,\B)$}
	\AxiomC{$(\A,\B),\Z\seq\W$}
	\LeftLabel{(\texttt{Cut-rel})}
	\BinaryInfC{$\X,\Z\seq\Y,\W$}
\end{prooftree}

\n The calculus obtained is this way will be called $\relKDAI$.

Let us consider the following symmetric counterpart of ($\texttt{Tra}\seq$):

\bigskip

\RuleCenter{%
	\begin{prooftree}
		\AxiomC{$\X \seq \Y,(\A,\B)$}
		\AxiomC{$\X \seq \Y,(\B,\C)$}
		\LeftLabel{($\seq\texttt{Tra}$)}
		\BinaryInfC{$\X \seq \Y,(\A,\C)$}
	\end{prooftree}
}

\bigskip

\n Using (\texttt{Cut-rel}) we can show that ($\seq\texttt{Tra}$) and ($\texttt{Tra}\seq$) are mutually derivable:

\begin{prooftree}
\def\defaultHypSeparation{\hskip 3pt}
\footnotesize
	\AxiomC{$\X \seq \Y,(\B,\C)$}
	\AxiomC{$\X \seq \Y,(\A,\B)$}
	\AxiomC{$(\A,\C)\seq(\A,\C)$}
    \LeftLabel{\scriptsize($\texttt{Tra}\seq$)}
	\UnaryInfC{$(\A,\B),(\B,\C)\seq(\A,\C)$}
    \LeftLabel{\scriptsize($\seq\texttt{Cut-rel}$)}
	\BinaryInfC{$(\B,\C),\X\seq\Y,(\A,\C)$}
    \LeftLabel{\scriptsize($\seq\texttt{Cut-rel}$)}
	\BinaryInfC{$\X\seq\Y,(\A,\C)$}
\end{prooftree}

\begin{prooftree}
\def\defaultHypSeparation{\hskip 3pt}
\footnotesize
	\AxiomC{$(\A,\B),(\B,\C),\X\seq\Y,(\A,\B)$}
	\AxiomC{$(\A,\B),(\B,\C),\X\seq\Y,(\B,\C)$}
    \LeftLabel{\scriptsize($\seq\texttt{Tra}$)}
	\BinaryInfC{$(\A,\B),(\B,\C),\X\seq\Y,(\A,\C)$}
	\AxiomC{$(\A,\C),\X\seq\Y$}
    \LeftLabel{\scriptsize($\texttt{Cut-rel}$)}
	\BinaryInfC{$(\A,\B),(\B,\C),\X\seq\Y$}
\end{prooftree}

Unfortunately, it is not possible to prove the admissibility of (\texttt{Cut-rel}). In fact, there is no other way to prove the valid sequent $(p,q),(p,r),(q\wedge r,s)\seq(p,s)$ other than using (\texttt{Cut-rel}):

\begin{prooftree}
\def\defaultHypSeparation{\hskip 3pt}
\footnotesize
	\AxiomC{$(p,q),(p,r)\seq(p,q)$}    
	\AxiomC{$(p,q),(p,r)\seq(p,r)$}
    \LeftLabel{\scriptsize($\seq\texttt{rel}\,\wedge$)}
	\BinaryInfC{$(p,q),(p,r)\seq(p,q\wedge r)$}
	\AxiomC{$(p,s)\seq(p,s)$}
    \LeftLabel{\scriptsize($\seq\texttt{Tra}$)}
	\UnaryInfC{$(p,q\wedge r),(q\wedge r,s)\seq(p,s)$}
    \LeftLabel{\scriptsize($\texttt{Cut-rel}$)}
	\BinaryInfC{$(p,q),(p,r),(q\wedge r,s)\seq(p,s)$}
\end{prooftree}

\n Note that there is no rule that allows for the introduction of $(q\wedge r,s)$. And also ($\texttt{Tra}\seq$) is not applicable.

Let us also note that by (\texttt{Cut-rel}), if we add axioms
\[
\X\seq\Y,(\A\ast\B,\A),\;\;\;\;\X\seq\Y,(\A\ast\B,\B)
\]
we don't need rule ($\seq\!\ast\,\texttt{rel}$). We can derive it, by means of ($\seq\texttt{Tra}$): 

\begin{prooftree}
\def\defaultHypSeparation{\hskip 3pt}
\small
	\AxiomC{$\X \seq \Y,(\A\ast\B,\B)$}
	\AxiomC{$\X \seq \Y,(\A\ast\B,\A)$}
	\AxiomC{$\X \seq \Y,(\B,\C),(\A,\C)$}
	\LeftLabel{\footnotesize($\seq\texttt{Tra}$)}
    \BinaryInfC{$\X \seq \Y,(\B,\C),(\A\ast\B,\C)$}
    \LeftLabel{\footnotesize($\seq\texttt{Tra}$)}
	\BinaryInfC{$\X \seq \Y,(\A\ast\B,\C),(\A\ast\B,\C)$}
\end{prooftree}

Now, for the system $\relKDAI$ we can prove that the full cut rule (\texttt{Cut}) is admissible.
         
\subsection{Approach 2: System $\labKDAI$}\label{sub:labKDAI}

The second system of sequent calculus we present is inspired by Jarmużek and Klonowski's tableaux for $\DAI$ (\cite{TJiMK2022b}). Again, we expand the set of formulas, but by different set of auxiliary expressions, namely labelled formulas: define $\Lab=\{(\varphi,l):\varphi\in\For\i l\in\mathbb{N}\}$. The intuitive reading of $(\varphi,l)$ is ``the content of $\A$ contains the denotation of label $l$'', or for short ``the label $l$ is an element of the content of $\A$''. The calculus $\labKDAI$ manipulates the formulas from $\labEx=\For\cup\Lab$. For the evaluation of the labelled formulas ($\A,l$), we need to use an additional function, namely the one that assigns elements of a universe of content to labels: for a content assignment model $\langle\ev,U,\iv\rangle$, and function $f\colon \mathbb{N}\fun \powerset(U)$, $\langle\ev,U,\iv,f\rangle\models(\A,l)\Wtw f(l)\in\iv(\A)$, and of course $\langle\ev,U,\iv,f\rangle\models\A\Wtw \langle\ev,U,\iv\rangle\models\A$. 

The complexity of a labelled formula $(\A,l)\in\Lab$ is the same as the complexity of $\A$. Similarly, the set of variables occurring in $(\A,l)$ is defined as $\var((\A,l)):=\var(\A)$.

As in the previous section, we use the following notational conventions for metavariables: lowercase Greek letters $\A,\B,\ldots$ stand for elements of $\For$, while $\alpha,\beta,\ldots$ stand for elements of $\labEx$ and uppercase Greek letters $\X,\Y,\ldots$ stand for subsets of $\labEx$.

Here are the rules of the system $\labKDAI$:

{
\small

\RuleCenter{%
\begin{prooftree}
\AxiomC{}
\noLine
\UnaryInfC{(\texttt{Ax}) $\alpha,\X\seq\Y,\alpha$,}
\end{prooftree}
}

\bigskip

\RulePair{
\begin{prooftree}
\AxiomC{$\X \seq \Y,\A$}
\LeftLabel{($\neg\!\seq$)}
\UnaryInfC{$\neg\A,\X \seq \Y$}
\end{prooftree}
}
{
\begin{prooftree}
\AxiomC{$\A,\X \seq \Y$}
\LeftLabel{($\seq\!\neg$)}
\UnaryInfC{$\X \seq \Y,\neg\A$}
\end{prooftree}
}

\bigskip

\RulePair{
\begin{prooftree}
\AxiomC{$\A,\B,\X \seq \Y$}
\LeftLabel{($\wedge\!\seq $)}
\UnaryInfC{$\A\wedge\B,\X \seq \Y$}
\end{prooftree}
}
{
\begin{prooftree}
\AxiomC{$\X \seq \Y,\A$}
\AxiomC{$\X \seq \Y,\B$}
\LeftLabel{($\seq\!\wedge$)}
\BinaryInfC{$\X \seq \Y,\A\wedge\B$}
\end{prooftree}
}

\bigskip

\RulePair{
\begin{prooftree}
\def\defaultHypSeparation{\hskip 1pt}
\AxiomC{$\X \seq \Y,\A$}
\AxiomC{$\B,\X \seq \Y$}
\LeftLabel{($\wto\,\seq\!\texttt{1}$)}
\BinaryInfC{$\A\wto\B,\X \seq \Y$}
\end{prooftree}
}
{
\begin{prooftree}
\def\defaultHypSeparation{\hskip 1pt}
\AxiomC{$\X \seq \Y,(\B,l)$}
\AxiomC{$(\A,l),\X \seq \Y$}
\LeftLabel{($\wto\,\seq\!\texttt{2}$)}
\BinaryInfC{$\A\wto\B,\X \seq \Y$}
\end{prooftree}
}

\vspace{0.25cm}

\hspace{9.6cm}where $l$ is arbitrary

\bigskip

\RuleCenter{
\begin{prooftree}
\AxiomC{$\A,\X \seq \Y,\B$}
\AxiomC{$(\B,l),\X \seq \Y,(\A,l)$}
\LeftLabel{($\seq\,\wto$)}
\BinaryInfC{$\X \seq \Y,\A\wto\B$}
\noLine
\UnaryInfC{}
\noLine
\UnaryInfC{where $l$ is fresh}
\end{prooftree}
}



\bigskip

\RulePair{
\begin{prooftree}
\AxiomC{$(\A,l),\X\seq \Y$}
\LeftLabel{($\neg\texttt{lab}\seq$)}
\UnaryInfC{$(\neg\A,l),\X \seq \Y$}
\end{prooftree}
}
{
\begin{prooftree}
\AxiomC{$\X \seq \Y,(\A,l)$}
\LeftLabel{($\seq\neg\texttt{lab}$)}
\UnaryInfC{$\X\seq \Y,(\neg\A,l)$}
\end{prooftree}
}

\bigskip

\RulePair{
\begin{prooftree}
\AxiomC{$(\A,l),\X\seq \Y$}
\AxiomC{$(\B,l),\X \seq \Y$}
\LeftLabel{($\ast\texttt{lab}\seq$)}
\BinaryInfC{$(\A\ast\B,l),\X \seq \Y$}
\end{prooftree}
}
%
%
{         
\begin{prooftree}
\AxiomC{$\X \seq\Y,(\A,l),(\B,l)$}
\LeftLabel{($\seq\ast\texttt{lab}$)}
\UnaryInfC{$\X\seq\Y,(\A\ast\B,l)$}
\end{prooftree}
}

\bigskip
	
\begin{center}
where $\ast\in\{\wedge,\wto\}$
\end{center}
}


As we can see, the calculus again has a standard axiom and standard rules for negation and conjunction. This time, however, there are two left-introduction rules for analytic implication, reflecting the fact that the content-inclusion relation is expressed by means of sequents. A sequent of the form $(\B,l)\seq(\A,l)$ allow us to express the fact that if $l$ belongs to the content of $\B$, then $l$ also belongs to the content of $\A$.

As before, we also need rules for labelled formulas. This time, for each connective occurring in a labelled formula, we have both a left-introduction rule and a right-introduction rule.      

\subsection{Approach 3: System $\KDAI$}

The second system of sequent calculus we present is inspired by Klonowski's natural deduction-like system for $\DAI$ (\cite{MK2026a}). This time, we don't expand the set of formulas by any set of auxiliary expressions. And sequent are interpreted in a standard way. 

As in the previous section, we use the following notational conventions for metavariables: lowercase Greek letters $\A,\B,\ldots$ stand for elements of $\For$.

Here are the rules of the system $\KDAI$:

\RuleCenter{
\begin{prooftree}
\AxiomC{}
\noLine
\UnaryInfC{(\texttt{Ax})$\,\A,\X\seq\Y,\A$}
\end{prooftree}
}

\bigskip

\RulePair{
\begin{prooftree}
\AxiomC{$\X \seq \Y,\A$}
\LeftLabel{($\neg\!\seq$)}
\UnaryInfC{$\neg\A,\X \seq \Y$}
\end{prooftree}
}
{
\begin{prooftree}
\AxiomC{$\A,\X \seq \Y$}
\LeftLabel{($\seq\!\neg$)}
\UnaryInfC{$\X \seq \Y,\neg\A$}
\end{prooftree}
}

\bigskip

\RulePair{
\begin{prooftree}
\AxiomC{$\A,\B,\X \seq \Y$}
\LeftLabel{($\wedge\!\seq $)}
\UnaryInfC{$\A\wedge\B,\X \seq \Y$}
\end{prooftree}
}
{
\begin{prooftree}
\AxiomC{$\X \seq \Y,\A$}
\AxiomC{$\X \seq \Y,\B$}
\LeftLabel{($\seq\!\wedge$)}
\BinaryInfC{$\X \seq \Y,\A\wedge\B$}
\end{prooftree}
}

\bigskip

\RuleCenter{
\begin{prooftree}
\AxiomC{$\X \seq \Y,\A$}
\AxiomC{$\B,\X \seq \Y$}
\LeftLabel{($\wto\,\seq$)}
\BinaryInfC{$\A\wto\B,\X \seq \Y$}
\end{prooftree}
}

\bigskip

\RuleCenter{
\begin{prooftree}
\AxiomC{$\A,\X\seq \Y,\B$}
\LeftLabel{($\seq\,\wto\texttt{1}$)}
\UnaryInfC{$\X \seq \Y,\A\wto\B$}
\noLine
\UnaryInfC{}
\noLine
\UnaryInfC{where $\var(\B)\subseteq\var(\A)$}
\end{prooftree}
}

\bigskip

\RuleCenter{         
\begin{prooftree}
\AxiomC{$\A,\X\seq \Y,\B$}
\AxiomC{$\X\seq \Y,\E\wto\D$}
\AxiomC{$\X\seq \Y,\D\wto\C$}
\LeftLabel{($\seq\,\wto\texttt{2}$)}
\TrinaryInfC{$\X \seq \Y,\A\wto\B$}
\noLine
\UnaryInfC{}
\noLine
\UnaryInfC{where $\var(\B)\subseteq\var(\C)$ and $\var(\E)\subseteq\var(\A)$}
\end{prooftree}
}

\bigskip

\RuleCenter{
\begin{prooftree}
\AxiomC{$\A,\X\seq \Y,\B$}
\AxiomC{$\X\seq \Y,\A\wto\C$}
\AxiomC{$\X\seq \Y,\A\wto\D$}
\LeftLabel{($\seq\,\wto\texttt{3}$)}
\TrinaryInfC{$\X \seq \Y,\A\wto\B$}
\noLine
\UnaryInfC{}
\noLine
\UnaryInfC{where $\var(\B)\subseteq\var(\C)\cup\var(\D)$}
\end{prooftree}
}

\bigskip

The calculus $\KDAI$ does not involve any auxiliary expressions. However, the elimination of auxiliary expressions comes at the cost of introducing three right-introduction rules for analytic implication. Moreover, the second and third rules violate the subformula property.

\section{Cut admissibility}

Here we collect the proofs that for each of the sequent calculi we have considered the full cut rule (that is the cut in which the cut formula can be any formula of the respective language) is admissible.

Strictly speaking, we have three full cut rules, one for each system, Nonethelss, we will denote them all by (\texttt{Cut}). This should generate no ambiguity though, because even if all three calculi will be considered in this section, only one at a time wil be studied, so there will be possibility of confusion about which rule we refer to by (\texttt{Cut}). Notice in particular that the shape of the rule is always the same:
\begin{prooftree}
	\AxiomC{$\X\seq\Y,\alpha$}
	\AxiomC{$\alpha,\Z\seq\W$}
	\LeftLabel{(\texttt{Cut})}
	\BinaryInfC{$\X,\Z\seq\Y,\W$}
\end{prooftree}
the sole difference is that the cut formula $\alpha$ could either be a standard formula belonging to $\For$, but depending on the calculus it could also be a pair of $\Rel$ or a labelled formula of $\Lab$.

The technique we will employ in proving cut admissibility for each system follows closely the strategy of \cite[p.39]{AI2021}. We describe it in detail here and we will apply it to all the next cut admissibility proofs in this Appendix.

The claim is that the cut rule (\texttt{Cut}) is admissible. We perform a double induction on the complexity of the cut formula $\alpha$ and the sum of the heights of the cut rule premises. The proof proceeds as follows:

\begin{enumerate}
	\item[1.] Basis: Consider applications of (\texttt{Cut}) with cut formula of complexity $0$.
	
	\begin{enumerate}
		\item[1.1.] Basis: Consider any application of (\texttt{Cut}) such that the sum of heights of its premises is $1$. Prove that this application of (\texttt{Cut}) is admissible.
		
		\item[1.2.] Inductive step: Assume that the claim holds for all the applications of (\texttt{Cut}) in which the sum of heights of the premises is up to $m\in\mathbb{N}$. Prove that any application (\texttt{Cut}) such that the sum of heights of its premises is $m+1$ is admissible.
	\end{enumerate}
	
	\item[2.] Inductive step: Assume that the claim holds for all the applications of (\texttt{Cut}) with cut formula of complexity up to $n\in\mathbb{N}$. Consider applications of (\texttt{Cut}) with the cut expression of complexity $n+1$.
	
	\begin{enumerate}
		\item[2.1.] Basis: Consider any application of (\texttt{Cut}) such that the sum of heights of its premises is $1$. Prove that this application of (\texttt{Cut}) is admissible.
		
		\item[2.2.] Inductive step: Assume that the claim holds for all the applications of (\texttt{Cut}) in which the sum of heights of the premises is up to $m\in\mathbb{N}$. Prove that any application (\texttt{Cut}) such that the sum of heights of its premises is $m+1$ is admissible.
	\end{enumerate}
\end{enumerate}

\n In the following, whenever we rewrite a proof tree and apply an instance of (\texttt{Cut}) which is admissible by the induction hypothesis on the complexity of the cut formula we label it by (\texttt{cmp}), while and application of cut admissible by the height of the derivation will be labelled by (\texttt{hgt}).

Observe that in Cases 1.1 and 2.1, since the sum of the heights of the two premises of a given application of the cut rule is equal to $1$, at least one of these premises must be an axiom. 

For the remaining Cases 1.2 and 2.2 we distinguish two possibilities: the cut expression is principal in both premises, or the cut expression is not principal in at least one premise. Notice in particular that Case 1.2 is covered entirely by the latter possibility.

After these considerations we can reduce the inductive proof to the following steps, which exhausts all the cases enumerated before while simulataneously greatly simplifying the reading:
\begin{enumerate}
	\item[A.] at least one premise is axiomatic;
	\item[B.] the cut formula is principal in both premsses;
	\item[C.] the cut formula is not principal in at least one premise.
\end{enumerate}

\n For all three cases, we will only focus on one of the two premises unless there is any significant difference in the strategy employed for in the cut elimination strategy between left and right premise. Furthermore, we will not consider the application of the rules for standard Boolean connectives, since in all systems we have rules that allow us to repeat the classical argument of cut elimination for those cases. 

We are going to make use of the weakening rule, which is admissible in all three calculi.
\begin{lm}
For $\X\subseteq\W,\Y\subseteq\Z$, the rule

\begin{prooftree}
\AxiomC{$\X\seq\Y$}
\LeftLabel{($\texttt{W}$)}
\UnaryInfC{$\W\seq\Z$}
\end{prooftree}

\medskip
    
\n is admissible in $\relKDAI,\labKDAI$ and $\KDAI$, where $\X,\Y,\W,\Z$ are sets of expressions in the language of the respective calculus. Furtermore, if $\X\seq\Y$ has a proof of height $n$ then $\W\seq\Z$ has a proof of the same height.
\end{lm}

The demonstration follows immediately by observing that any proof of $\X\seq\Y$ can be rewritten as a proof of $\W\seq\Z$, by adding the elements of $\W\backslash\X$ to the left and of $\Z\backslash\Y$ to the right of each sequent of the proof.

\subsection{Cut admissibility for $\relKDAI$}

Remember that the formulas from which the sequents of $\relKDAI$ are built are $\relEx=\For\cup\Rel$. Since the double inductive proof uses as one parameter the complexity of the cut formula, recall that for $(\varphi,\psi)\in\Rel$ its complexity is the maximum of the complexities of $\varphi$ and $\psi$.

\begin{tw}\label{th:cut_admiss_relKDAI}
	The cut rule is admissible in $\relKDAI$:
	\begin{prooftree}
		\AxiomC{$\X\seq\Y,\alpha$}
		\AxiomC{$\alpha,\Z\seq\W$}
		\LeftLabel{(\texttt{Cut})}
		\BinaryInfC{$\X,\Z\seq\Y,\W$}
	\end{prooftree}
	where $\alpha\in\relEx$, $\X,\Y,\Z,\W\in\powerset_{\sf fin}(\relEx)$.
\end{tw}

\begin{proof}
We proceed by double induction on the complexity of the cut formula $\alpha\in\relEx$ and the sum of the heights of the cut rule premises, following the general strategy described above.	

\vspace{0.2cm}

\n \textbf{Case A}: At least one premise is axiomatic. Let us focus on the left node (the right one is similar). When the axiomatic node is an instance of (\texttt{Ax}) and the cut formula is active, we have the following proof:
\vspace{-0.25cm}
\begin{prooftree}
	\AxiomC{$\alpha,\X\seq\Y,\alpha$}
	\AxiomC{\vdots}
	\noLine
	\UnaryInfC{$\alpha,\Z\seq\W$}
	\LeftLabel{(\texttt{Cut})}
	\BinaryInfC{$\alpha,\X,\Z\seq\Y,\W$}
\end{prooftree}
Since $\vdash_{\relKDAI}\alpha,\Z\seq\W$ then $\vdash_{\relKDAI}\alpha,\X,\Z\seq\Y,\W$, using admissibility of (\texttt{W}). 

When the axiomatic node is an instance of ($\seq\texttt{Ref}$) and the cut formula is active, we substitute the application of full cut for (\texttt{Cut-rel}).

In case the cut formula is not active, we have the following proof:
\vspace{-0.25cm}
\begin{prooftree}
	\AxiomC{$\beta,\X\seq\Y,\beta,\alpha$}
	\AxiomC{\vdots}
	\noLine
	\UnaryInfC{$\alpha,\Z\seq\W$}
	\LeftLabel{(\texttt{Cut})}
	\BinaryInfC{$\beta,\X,\Z\seq\Y,\W,\beta$}
\end{prooftree}
Then $\vdash_{\relKDAI} \beta,\X,\Z\seq\Y,\W,\beta$ by (\texttt{Ax}). The case when the axiomatic node is of the form ($\seq\texttt{Ref}$) $\X\seq\Y,(\varphi,\varphi),\alpha$, with $\alpha$ the cut formula, is solved by using ($\seq\texttt{Ref}$) and (\texttt{W}).

\vspace{0.2cm}

\n \textbf{Case B}: The cut formula is principal in both premises.

The first possibility to consider is when one of the nodes of the premises of cut is obtained by the application of (\texttt{Cut-rel}), which is a primitive rule of the system. Focusing on the left premise (the case for the right is similar), let us consider the following proof:
\vspace{-0.25cm}
\begin{prooftree}
	\AxiomC{\vdots}
	\noLine
	\UnaryInfC{$\X\seq\Y,\alpha,(\A,\B)$}
	\AxiomC{\vdots}
	\noLine
	\UnaryInfC{$(\A,\B),\X\seq\Y,\alpha$}
    \LeftLabel{(\texttt{Cut-rel})}
	\BinaryInfC{$\X\seq\Y,\alpha$}
	\AxiomC{\vdots}
	\noLine
	\UnaryInfC{$\alpha,\Z\seq\W$}
	\LeftLabel{(\texttt{Cut})}
	\BinaryInfC{$\X,\Z\seq\Y,\W$}
\end{prooftree}

We can replace it with the following proof:
\vspace{-0.25cm}
\begin{prooftree}
	\AxiomC{\vdots}
	\noLine
	\UnaryInfC{$\X\seq\Y,\alpha,(\A,\B)$}
	\AxiomC{\vdots}
	\noLine
	\UnaryInfC{$(\A,\B),\X\seq\Y,\alpha$}
	\AxiomC{\vdots}
	\noLine
	\UnaryInfC{$\alpha,\Z\seq\W$}
	\LeftLabel{(\texttt{hgt})}
	\BinaryInfC{$(\A,\B),\X,\Z\seq\Y,\W$}
	\LeftLabel{(\texttt{Cut-rel})}
	\BinaryInfC{$\X,\Z\seq\Y,\W$}
\end{prooftree}

The only remaining interesting possibility to consider in that of implication. Observe that all the cases in which the cut formula is a pair are immediately rewritten by applying (\texttt{Cut-rel}) instead.

Consider the proof:
\vspace{-0.25cm}
\begin{prooftree}
\def\defaultHypSeparation{\hskip 4pt}
\footnotesize
	\AxiomC{\vdots}
	\noLine
	\UnaryInfC{$\A,\X\seq\Y,\B$}
	\AxiomC{\vdots}
	\noLine
	\UnaryInfC{$\X\seq\Y,(\A,\B)$}
    \LeftLabel{\footnotesize ($\seq\,\wto$)}
	\BinaryInfC{$\X\seq\Y,\A\wto\B$}
	\AxiomC{\vdots}
	\noLine
	\UnaryInfC{$(\A,\B),\Z\seq\W,\A$}
	\AxiomC{\vdots}
	\noLine
	\UnaryInfC{$\B,(\A,\B),\Z\seq\W$}
    \LeftLabel{\footnotesize ($\wto\,\seq$)}
	\BinaryInfC{$\A\wto\B,\Z\seq\W$}
	\LeftLabel{\footnotesize (\texttt{Cut})}
	\BinaryInfC{$\X,\Z\seq\Y,\W$}
\end{prooftree}
We can replace it with: 
\vspace{-0.5cm}
\begin{prooftree}
\def\defaultHypSeparation{\hskip 4pt}
	\scriptsize
	\AxiomC{\vdots}
	\noLine
	\UnaryInfC{$\X\seq\Y,(\A,\B)$}
	\AxiomC{\vdots}
	\noLine
	\UnaryInfC{$(\A,\B),\Z\seq\W,\A$}
	\LeftLabel{\tiny (\texttt{Cut-rel})\,}
	\BinaryInfC{$\X,\Z\seq\Y,\W,\A$}
	\AxiomC{\vdots}
	\noLine
	\UnaryInfC{\hspace{-0.4cm}$\A,\X\seq\Y,\B$}
	\LeftLabel{\tiny (\texttt{cmp})\,}
	\BinaryInfC{$\X,\Z\seq\Y,\W,\B$}
	\AxiomC{\vdots}
	\noLine
	\UnaryInfC{$\X\seq\Y,(\A,\B)$}
	\AxiomC{\vdots}
	\noLine
	\UnaryInfC{$\B,(\A,\B),\Z\seq\W$}
	\LeftLabel{\tiny (\texttt{Cut-rel})\,}
	\BinaryInfC{$\B,\X,\Z\seq\Y,\W$}
	\LeftLabel{(\texttt{cmp})\,}
	\BinaryInfC{$\X,\Z\seq\Y,\W$}	
\end{prooftree}

\n \textbf{Case C}: The cut formula is principal in both premises.

As in case A, we have to consider when one of the nodes of the premises of cut is obtained by the application of (\texttt{Cut-rel}), by this situation is dealt with in the exact same manner as previously.

Without loss of generality we can assume the cut formula to belong to $\For$, since otherwise the application of cut can be substituted by (\texttt{Cut-rel}). 

\begin{itemize}
	
	\item Let us consider the following proof:
    \vspace{-0.5cm}
	\begin{prooftree}
		\AxiomC{\vdots}
		\noLine
		\UnaryInfC{$(\A,\B),\X\seq\Y,\A,\C$}
		\AxiomC{\vdots}
		\noLine
		\UnaryInfC{$\B,(\A,\B),\X\seq\Y,\C$}
        \LeftLabel{($\wto\,\seq$)}
		\BinaryInfC{$\A\wto\B,\X\seq\Y,\C$}
		\AxiomC{\vdots}
		\noLine
		\UnaryInfC{$\C,\Z\seq\W$}
		\LeftLabel{(\texttt{Cut})}
		\BinaryInfC{$\A\wto\B,\X,\Z\seq\Y,\W$}
	\end{prooftree}
	
	We can replace it with the following proof:
	\vspace{-0.75cm}
	\begin{prooftree}
    \def\defaultHypSeparation{\hskip 10pt}
	\footnotesize
		\AxiomC{\vdots}
		\noLine
		\UnaryInfC{$(\A,\B),\X\seq\Y,\A,\C$}
		\AxiomC{\vdots}
		\noLine
		\UnaryInfC{\hspace{0cm}$\C,\Z\seq\W$}
		\LeftLabel{\scriptsize(\texttt{hgt})}
		\BinaryInfC{$(\A,\B),\X,\Z\seq\Y,\W,\A$}
		\AxiomC{\vdots}
		\noLine
		\UnaryInfC{$\B,(\A,\B),\X\seq\Y,\C$}
		\AxiomC{\vdots}
		\noLine
		\UnaryInfC{\hspace{0cm}$\C,\Z\seq\W$}
		\LeftLabel{\scriptsize(\texttt{hgt})}
		\BinaryInfC{$\B,(\A,\B),\X,\Z\seq\Y,\W$}
        \LeftLabel{($\wto\,\seq$)}
		\BinaryInfC{$\A\wto\B,\X,\Z\seq\Y,\W$}
	\end{prooftree}
	
	\item Let us consider the following proof:
    \vspace{-0.5cm}
	\begin{prooftree}
		\AxiomC{\vdots}
		\noLine
		\UnaryInfC{$\A,\X\seq\Y,\B,\C$}
		\AxiomC{\vdots}
		\noLine
		\UnaryInfC{$\X\seq\Y,(\A,\B),\C$}
        \LeftLabel{($\seq\,\wto$)}
		\BinaryInfC{$\X\seq\Y,\A\wto\B,\C$}
		\AxiomC{\vdots}
		\noLine
		\UnaryInfC{$\C,\Z\seq\W$}
		\LeftLabel{(\texttt{Cut})}
		\BinaryInfC{$\X,\Z\seq\Y,\W,\A\wto\B$}
	\end{prooftree}
	
	We can replace it with the following proof:
	\vspace{-0.5cm}
	\begin{prooftree}
    \def\defaultHypSeparation{\hskip 10pt}
	\footnotesize
		\AxiomC{\vdots}
		\noLine
		\UnaryInfC{$\A,\X\seq\Y,\B,\C$}
		\AxiomC{\vdots}
		\noLine
		\UnaryInfC{$\C,\Z\seq\W$}
		\LeftLabel{(\texttt{hgt})}
		\BinaryInfC{$\A,\X,\Z\seq\Y,\W,\B$}
		\AxiomC{\vdots}
		\noLine
		\UnaryInfC{$\X\seq\Y,(\A,\B),\C$}
		\AxiomC{\vdots}
		\noLine
		\UnaryInfC{$\C,\Z\seq\W$}
		\LeftLabel{(\texttt{hgt})}
		\BinaryInfC{$\X,\Z\seq\Y,\W,(\A,\B)$}
        \LeftLabel{($\seq\,\wto$)}
		\BinaryInfC{$\X,\Z\seq\Y,\W,\A\wto\B$}
	\end{prooftree}
	
	\item Let us consider the following proof:
    \vspace{-0.5cm}
	\begin{prooftree}
		\AxiomC{\vdots}
		\noLine
		\UnaryInfC{$(\A,\B),\X\seq\Y,\C$}
        \LeftLabel{($\neg\,\texttt{rel}\!\seq$)}
		\UnaryInfC{$(\neg\A,\B),\X\seq\Y,\C$}
		\AxiomC{\vdots}
		\noLine
		\UnaryInfC{$\C,\Z\seq\W$}
		\LeftLabel{(\texttt{Cut})}
		\BinaryInfC{$(\neg\A,\B),\X,\Z\seq\Y,\W$}
	\end{prooftree}
	We can replace it with the following one:
    \vspace{-0.5cm}
	\begin{prooftree}
		\AxiomC{\vdots}
		\noLine
		\UnaryInfC{$(\A,\B),\X\seq\Y,\C$}
		\AxiomC{\vdots}
		\noLine
		\UnaryInfC{$\C,\Z\seq\W$}
		\LeftLabel{(\texttt{hgt})}
		\BinaryInfC{$(\A,\B),\X\seq\Y$}
        \LeftLabel{($\neg\,\texttt{rel}\!\seq$)}
		\UnaryInfC{$(\neg\A,\B),\X,\Z\seq\Y,\W$}
	\end{prooftree}
	The case for the introduction of negation in the right component of the pair (${\texttt{rel}\neg}\seq$) is similar.
	
	\item Let us consider the following proof:
    \vspace{-0.5cm}
	\begin{prooftree}
		\AxiomC{\vdots}
		\noLine
		\UnaryInfC{$(\A,\B),(\A,\C),\X,\seq\Y,\xi$}
        \LeftLabel{($\texttt{rel}\,\ast\seq$)}
		\UnaryInfC{$(\A,\B\ast\C),\X\seq\Y,\xi$}
		\AxiomC{\vdots}
		\noLine
		\UnaryInfC{$\xi,\Z\seq\W$}
		\LeftLabel{(\texttt{Cut})}
		\BinaryInfC{$(\A,\B\ast\C),\X,\Z\seq\Y,\W$}
	\end{prooftree}
	We can replace it with the following proof:
    \vspace{-0.5cm}
	\begin{prooftree}
		\AxiomC{\vdots}
		\noLine
		\UnaryInfC{$(\A,\B),(\A,\C),\X,\seq\Y,\xi$}
		\AxiomC{\vdots}
		\noLine
		\UnaryInfC{$\xi,\Z\seq\W$}
		\LeftLabel{(\texttt{hgt})}
		\BinaryInfC{$(\A,\B),(\A,\C),\X,\seq\Y$}
        \LeftLabel{($\texttt{rel}\,\ast\seq$)}
		\UnaryInfC{$(\A,\B\ast\C),\X,\Z\seq\Y,\W$}
	\end{prooftree}
	The case for the introduction of a binary connective in the left component of the pair when on the right side of the sequent ($\seq \!\ast\,\texttt{rel}$) is similar.
	
	\item Let us consider the following proof:
    \vspace{-0.25cm}
	\begin{prooftree}
		\AxiomC{\vdots}
		\noLine
		\UnaryInfC{$\X\seq\Y,(\A,\B),\xi$}
		\AxiomC{\vdots}
		\noLine
		\UnaryInfC{$\X\seq\Y,(\A,\C),\xi$}
        \LeftLabel{($\seq\texttt{rel}\,\ast$)}
		\BinaryInfC{$\X\seq\Y,(\A,\B\ast\C),\xi$}
		\AxiomC{\vdots}
		\noLine
		\UnaryInfC{$\xi,\Z\seq\W$}
		\LeftLabel{(\texttt{Cut})}
		\BinaryInfC{$\X,\Z\seq\Y,\W,(\A,\B\ast\C)$}
	\end{prooftree}
	We can replace it with the following proof:
    \vspace{-0.5cm}
	\begin{prooftree}
    \def\defaultHypSeparation{\hskip 8pt}
	\small
		\AxiomC{\vdots}
		\noLine
		\UnaryInfC{$\X\seq\Y,(\A,\B),\xi$}
		\AxiomC{\vdots}
		\noLine
		\UnaryInfC{$\xi,\Z\seq\W$}
		\LeftLabel{\footnotesize(\texttt{hgt})}
		\BinaryInfC{$\X,\Z\seq\Y,\W,(\A,\B)$}
		\AxiomC{\vdots}
		\noLine
		\UnaryInfC{$\X\seq\Y,(\A,\C),\xi$}
		\AxiomC{\vdots}
		\noLine
		\UnaryInfC{$\xi,\Z\seq\W$}
		\LeftLabel{\footnotesize(\texttt{hgt})}
		\BinaryInfC{$\X,\Z\seq\Y,\W,(\A,\C)$}
        \LeftLabel{\footnotesize($\seq\texttt{rel}\,\ast$)}
		\BinaryInfC{$\X,\Z\seq\Y,\W,(\A,\B\ast\C)$}
	\end{prooftree}
	
	\item Let us consider the following proof:
    \vspace{-0.25cm}
	\begin{prooftree}
		\AxiomC{\vdots}
		\noLine
		\UnaryInfC{$(\A,\C),\X\seq\Y,\xi$}
        \LeftLabel{($\texttt{Tra}\seq$)}
		\UnaryInfC{$(\A,\B),(\B,\C),\X\seq\Y,\xi$}
		\AxiomC{\vdots}
		\noLine
		\UnaryInfC{$\xi,\Z\seq\W$}
		\LeftLabel{(\texttt{Cut})}
		\BinaryInfC{$(\A,\B),(\B,\C),\X,\Z\seq\Y,\W$}
	\end{prooftree}
	We can replace it with the following proof:
    \vspace{-0.25cm}
	\begin{prooftree}
		\AxiomC{\vdots}
		\noLine
		\UnaryInfC{$(\A,\C),\X\seq\Y,\xi$}
		\AxiomC{\vdots}
		\noLine
		\UnaryInfC{$\xi,\Z\seq\W$}
		\LeftLabel{(\texttt{hgt})}
		\BinaryInfC{$(\A,\C),\X,\Z\seq\Y,\W$}
        \LeftLabel{($\texttt{Tra}\seq$)}
		\UnaryInfC{$(\A,\B),(\B,\C),\X,\Z\seq\Y,\W$}
	\end{prooftree}
	
\end{itemize}

\end{proof}

\subsection{Cut admissibility for $\labKDAI$}

Recall that the sequents of $\labKDAI$ are composed by formulas of $\labEx=\For\cup\Lab$, while the complexity of a labelled formula $(\varphi,l)\in\Lab$ is the complexity of $\varphi$.

Let us now present a lemma that will be needed in the proof of the next theorem. For this purpose we define the replacement of labels, for every $\alpha\in\labEx$, for every $l,k\in\mathbb{N}$ we put:
\begin{flalign*}
\alpha[l/k]:=&\begin{cases}
\A\quad &\text{ if }\alpha=\A,\text{ for some }\A\in\For\\
(\A,k)\quad &\text{ if }\alpha=(\A,l),\text{ for some }\A\in\For\\
(\A,j)\quad &\text{ if }\alpha=(\A,j),\text{ for some }\A\in\For,\text{ for some }j\neq l
\end{cases}&&    
\end{flalign*}
For every $\X\in\powerset_{\sf fin}(\labEx)$, $\X[l/k]:=\{\alpha[l/k]:\alpha\in\X\}$, and for every $\X,\Y\in\powerset_{\sf fin}(\labEx)$, $(\X\seq\Y)[l/k]:=\X[l/k]\seq\Y[l/k]$. 

\begin{fa}\label{fa:label-replacement}
For every $\X,\Y\in\powerset_{\sf fin}(\labEx)$, for every $l,k\in\mathbb{N}$, if $\vdash_{\labKDAI}\X\seq\Y$, then $\vdash_{\labKDAI}(\X\seq\Y)[l/k]$.
\end{fa}

\begin{proof}
We use induction on the length of the proof of $\X\seq\Y$. Since the proof is standard, let us consider only the inductive step and the case for ($\seq\wto$).

Let $\Y=\Y^{\prime},\A\wto\B$, for some $\Y^{\prime}\in\powerset_{\sf fin}(\labEx)$, $\A,\B\in\For$, and suppose we obtain $\X\seq\Y^{\prime},\A\wto\B$ by ($\seq\wto$). 
Thus, $\vdash_{\labKDAI}\A,\X\seq\Y^{\prime},\B$ and $\vdash_{\labKDAI}(\B,j),\X\seq\Y^{\prime},(\A,j)$, where $j$ is a fresh label not occurring in any expression in $\X$ or $\Y$. By the inductive hypothesis, $\vdash_{\labKDAI}(\A,\X\seq\Y^{\prime},\B)[l/k]$ and $\vdash_{\labKDAI}((\B,j),\X\seq\Y^{\prime},(\A,j))[l/k]$. 
Let us consider two cases: (a) $j=l$, and (b) $j\neq l$. 

For case (a). We obtain $(\A,\X\seq\Y^{\prime},\B)[l/k]=\A,\X\seq\Y^{\prime},\B$ and $((\B,j),\X\seq\Y^{\prime},(\A,j))[l/k]=((\B,l),\X\seq\Y^{\prime},(\A,l))$. By ($\seq\wto$), $\vdash_{\labKDAI}\X\seq\Y^{\prime},\A\wto\B$. By the definition of replacement of labels and ($\seq\wto$), $\vdash_{\labKDAI}(\X\seq\Y^{\prime},\A\wto\B)[l/k]$.

For case (b). Let $i\neq k$ and $i$ be fresh in $\X,\Y$. By the inductive hypothesis, $\vdash_{\labKDAI}(\B,i),\X\seq\Y^{\prime},(\A,i)$, since $\X[j/i]=\X$ and $\Y^{\prime}[j/i]=\Y^{\prime}$. Again, by the inductive hypothesis, $\vdash_{\labKDAI}((\B,i),\X\seq\Y^{\prime},(\A,i))[l/k]$. By the definition of replacement of labels, $\vdash_{\labKDAI}\A,\X[l/k]\seq\Y^{\prime}[l/k],\B$ and $\vdash_{\labKDAI}(\B,i),\X[l/k]\seq\Y^{\prime}[l/k],(\A,i)$ and $i$ is fresh in $\X[l/k],\Y^{\prime}[l/k]$. By ($\seq\wto$), $\X[l/k]\seq\Y^{\prime}[l/k],\A\wto\B$. By the definition of replacement of labels, $(\X\seq\Y^{\prime},\A\wto\B)[l/k]$
\end{proof}

\begin{tw}
	The cut rule is admissible in $\labKDAI$:
	\begin{prooftree}
		\AxiomC{$\X\seq\Y,\alpha$}
		\AxiomC{$\alpha,\Z\seq\W$}
		\LeftLabel{(\texttt{Cut})}
		\BinaryInfC{$\X,\Z\seq\Y,\W$}
	\end{prooftree}
	where $\alpha\in\labEx$ and $\X,\Y,\Z,\W\in\powerset_{\sf fin}(\labEx)$.
\end{tw}

\begin{proof}
We proceed by double induction on the complexity of the cut formula $\alpha\in\labEx$ and the sum of the heights of the cut rule premises. 

\vspace{0.2cm}

\n \textbf{Case A}: At least one premise is axiomatic. Let us focus on the left node (the right one is similar). The following possibilities arise: a) the cut expression is active, and b) the cut expression is parametric.

Let us consider a). We have the following proof:
\vspace{-0.25cm}
\begin{prooftree}
	\AxiomC{$\alpha,\X\seq\Y,\alpha$}
	\AxiomC{\vdots}
	\noLine
	\UnaryInfC{$\alpha,\Z\seq\W$}
	\LeftLabel{(\texttt{Cut})}
	\BinaryInfC{$\alpha,\X,\Z\seq\Y,\W$}
\end{prooftree}
Then, $\vdash_{\labKDAI}\alpha,\X,\Z\seq\Y,\W$, since $\vdash_{\labKDAI}\alpha,\Z\seq\W$ and (\texttt{W}) is admissible.

Let us consider b). We have the following proof:
\vspace{-0.25cm}
\begin{prooftree}
	\AxiomC{$\beta,\X\seq\Y,\beta,\alpha$}
	\AxiomC{\vdots}
	\noLine
	\UnaryInfC{$\alpha,\Z\seq\W$}
	\LeftLabel{(\texttt{Cut})}
	\BinaryInfC{$\beta,\X,\Z\seq\Y,\W,\beta$}
\end{prooftree}
Then, $\vdash_{\labKDAI}\beta,\X,\Z\seq\Y,\W,\beta$ by (\texttt{Ax}).

\vspace{0.2cm}

\n \textbf{Case B}: The cut formula is principal in both premises.
We consider only the cases involving implication and labelled expressions formed by means of negation or an arbitrary binary connective.

\begin{itemize}
	
	\item Let us consider the following proof:
    \vspace{-0.5cm}
	{\def\defaultHypSeparation{\hskip 8pt}
	\footnotesize
		\begin{prooftree}
			\AxiomC{\vdots}
			\noLine
			\UnaryInfC{$\A,\X\seq\Y,\B$}
			\AxiomC{\vdots}
			\noLine
			\UnaryInfC{$(\B,l),\X\seq\Y,(\A,l)$}
            \LeftLabel{($\seq\,\wto$)}
			\BinaryInfC{$\X\seq\Y,\A\wto\B$}
			\AxiomC{\vdots}
			\noLine
			\UnaryInfC{$\Z\seq\W,\A$}
			\AxiomC{\vdots}
			\noLine
			\UnaryInfC{$\B,\Z\seq\W$}
            \LeftLabel{($\wto\,\seq\!\texttt{1}$)}
			\BinaryInfC{$\A\wto\B,\Z\seq\W$}
			\LeftLabel{(\texttt{Cut})}
			\BinaryInfC{$\X,\Z\seq\Y,\W$}
		\end{prooftree}
	}
	We can replace it with the following proof: 
    \vspace{-0.5cm}
	\begin{prooftree}
		\AxiomC{\vdots}
		\noLine
		\UnaryInfC{$\Z\seq\W,\A$}    
		\AxiomC{\vdots}
		\noLine
		\UnaryInfC{$\A,\X\seq\Y,\B$}
		\LeftLabel{(\texttt{hgt})}
		\BinaryInfC{$\X,\Z\seq\Y,\W,\B$}
		\AxiomC{\vdots}
		\noLine
		\UnaryInfC{$\B,\Z\seq\W$}
		\UnaryInfC{$\B,\X,\Z\seq\Y,\W$}
		\LeftLabel{(\texttt{cmp})}
		\BinaryInfC{$\X,\Z\seq\Y,\W$}
	\end{prooftree}

	\item Let us consider the following proof:
    \vspace{-0.5cm}
	{\def\defaultHypSeparation{\hskip 8pt}
	\scriptsize
		\begin{prooftree}
			\AxiomC{\vdots}
			\noLine
			\UnaryInfC{$\A,\X\seq\Y,\B$}
			\AxiomC{\vdots}
			\noLine
			\UnaryInfC{$(\B,l),\X\seq\Y,(\A,l)$}
            \LeftLabel{($\seq\,\wto$)}
			\BinaryInfC{$\X\seq\Y,\A\wto\B$}
			\AxiomC{\vdots}
			\noLine
			\UnaryInfC{$\Z\seq\W,(\B,l)$}
			\AxiomC{\vdots}
			\noLine
			\UnaryInfC{$(\A,l),\Z\seq\W$}
            \LeftLabel{($\wto\,\seq\!\texttt{2}$)}
			\BinaryInfC{$\A\wto\B,\Z\seq\W$}
			\LeftLabel{(\texttt{Cut})}
			\BinaryInfC{$\X,\Z\seq\Y,\W$}
		\end{prooftree}
	}
	We can replace it with the following proof: 
    \vspace{-0.5cm}
	\begin{prooftree}
		\AxiomC{\vdots}
		\noLine
		\UnaryInfC{$\Z\seq\W,(\B,l)$}    
		\AxiomC{\vdots}
		\noLine
		\UnaryInfC{$(\B,l),\X\seq\Y,(\A,l)$}
		\LeftLabel{(\texttt{hgt})}
		\BinaryInfC{$\X,\Z\seq\Y,\W,(\A,l)$}
		\AxiomC{\vdots}
		\noLine
		\UnaryInfC{$(\A,l),\Z\seq\W$}
		\UnaryInfC{$(\A,l),\X,\Z\seq\Y,\W$}
		\LeftLabel{(\texttt{cmp})}
		\BinaryInfC{$\X,\Z\seq\Y,\W$}
	\end{prooftree}

	\item Let us consider the following proof:
    \vspace{-0.5cm}
	\begin{prooftree}
		\AxiomC{\vdots}
		\noLine
		\UnaryInfC{$\X\seq\Y,(\A,l)$}
        \LeftLabel{($\neg\texttt{lab}\seq$)}
		\UnaryInfC{$\X\seq\Y,(\neg\A,l)$}
		\AxiomC{\vdots}
		\noLine
		\UnaryInfC{$(\A,l),\Z\seq\W$}
        \LeftLabel{($\neg\texttt{lab}\seq$)}
		\UnaryInfC{$(\neg\A,l),\Z\seq\W$}
		\LeftLabel{(\texttt{Cut})}
		\BinaryInfC{$\X,\Z\seq\Y,\W$}
	\end{prooftree}
	We can replace it with the following proof:
    \vspace{-0.5cm}
	\begin{prooftree}
		\AxiomC{\vdots}
		\noLine
		\UnaryInfC{$\X\seq\Y,(\A,l)$}
		\AxiomC{\vdots}
		\noLine
		\UnaryInfC{$(\A,l),\Z\seq\W$}
		\LeftLabel{(\texttt{cmp})}
		\BinaryInfC{$\X,\Z\seq\Y,\W$}
	\end{prooftree}
	
	\item Let us consider the following proof:
    \vspace{-0.75cm}
	\begin{prooftree}
        \def\defaultHypSeparation{\hskip 8pt}
	    \small
		\AxiomC{\vdots}
		\noLine
		\UnaryInfC{$\X\seq\Y,(\A,l),(\B,l)$}
        \LeftLabel{($\seq\!\ast\texttt{lab}$)}
		\UnaryInfC{$\X\seq\Y,(\A\ast\B,l)$}
		\AxiomC{\vdots}
		\noLine
		\UnaryInfC{$(\A,l),\Z\seq\W$}
		\AxiomC{\vdots}
		\noLine
		\UnaryInfC{$(\B,l),\Z\seq\W$}
        \LeftLabel{($\ast\texttt{lab}\seq$)}
		\BinaryInfC{$(\A\ast\B,l),\Z\seq\W$}
		\LeftLabel{(\texttt{Cut})}
		\BinaryInfC{$\X,\Z\seq\Y,\W$}
	\end{prooftree}
	We can replace it with the following proof:
    \vspace{-0.5cm}
	\begin{prooftree}
        \def\defaultHypSeparation{\hskip 8pt}
	    \small
		\AxiomC{\vdots}
		\noLine
		\UnaryInfC{$\X\seq\Y,(\A,l),(\B,l)$}
		\AxiomC{\vdots}
		\noLine
		\UnaryInfC{$(\B,l),\Z\seq\W$}
		\LeftLabel{(\texttt{hgt})}
		\BinaryInfC{$\X,\Z\seq\Y,\W,(\A,l)$}
		\AxiomC{\vdots}
		\noLine
		\UnaryInfC{$(\A,l),\Z\seq\W$}
        \LeftLabel{(\texttt{W})}
		\UnaryInfC{$(\A,l),\X,\Z\seq\W,\Y$}
		\LeftLabel{(\texttt{cmp})}
		\BinaryInfC{$\X,\Z\seq\Y,\W$}    
	\end{prooftree}
	
\end{itemize}


\n \textbf{Case C}: The cut formula is principal in both premises. We consider only the cases involving implication and labelled expressions formed by means of negation or an arbitrary binary connective.

\begin{itemize}
	
	\item Let us consider the following proof:
    \vspace{-0.5cm}
	{
		\begin{prooftree}
            \def\defaultHypSeparation{\hskip 8pt}
			\AxiomC{\vdots}
			\noLine
			\UnaryInfC{$\X\seq\Y,\C$}
			\AxiomC{\vdots}
			\noLine
			\UnaryInfC{$\C,\Z\seq\W,\alpha$}
			\AxiomC{\vdots}
			\noLine
			\UnaryInfC{$\C,\beta,\Z\seq\W$}
            \LeftLabel{($\wto\,\seq\!\texttt{n}$)}
			\BinaryInfC{$\C,\A\wto\B,\Z\seq\W$}
			\LeftLabel{(\texttt{Cut})}
			\BinaryInfC{$\A\wto\B,\X,\Z\seq\Y,\W$}
		\end{prooftree}
	}
	where either $\texttt{n}=\texttt{1}$, $\alpha=\A$ and $\beta=\B$, or $\texttt{n}=\texttt{2}$, $\alpha=(\B,l)$ and $\beta=(\A,l)$. 
	We can replace it with the following proof:
    \vspace{-0.5cm}
	\begin{prooftree}
        \def\defaultHypSeparation{\hskip 10pt}
	    \small
		\AxiomC{\vdots}
		\noLine
		\UnaryInfC{$\X\seq\Y,\C$}
		\AxiomC{\vdots}
		\noLine
		\UnaryInfC{$\C,\Z\seq\W,\alpha$}
		\LeftLabel{(\texttt{hgt})}
		\BinaryInfC{$\X,\Z\seq\Y,\W,\alpha$}
		\AxiomC{\vdots}
		\noLine
		\UnaryInfC{$\X\seq\Y,\C$}
		\AxiomC{\vdots}
		\noLine
		\UnaryInfC{$\C,\beta,\Z\seq\W$}
		\LeftLabel{(\texttt{hgt})}
		\BinaryInfC{$\beta,\X,\Z\seq\Y,\W$}
        \LeftLabel{($\wto\,\seq\!\texttt{n}$)}
		\BinaryInfC{$\A\wto\B,\X,\Z\seq\Y,\W$}
	\end{prooftree}
	
	The case where the last inference in the left premise derivation of (\texttt{Cut}) is an application of the labelled version of left-introduction rule for implication is handled similarly.

	\item Let us consider the following proof:
    \vspace{-0.5cm}
	\begin{prooftree}
        \def\defaultHypSeparation{\hskip 8pt}
		\AxiomC{\vdots}
		\noLine
		\UnaryInfC{$\X\seq\Y,\C$}
		\AxiomC{\vdots}
		\noLine
		\UnaryInfC{$\C,\A,\Z\seq\W,\B$}
		\AxiomC{\vdots}
		\noLine
		\UnaryInfC{$\C,(\B,l),\Z\seq\W,(\A,l)$}
        \LeftLabel{($\seq\,\wto$)}
		\BinaryInfC{$\C,\Z\seq\W,\A\wto\B$}
		\LeftLabel{(\texttt{Cut})}
		\BinaryInfC{$\X,\Z\seq\Y,\W,\A\wto\B$}
	\end{prooftree}
	Let $i$ be a fresh label not occurring in any expression in $\X,\Y,\Z$, or $\W$. We can replace the proof under consideration by the following proof:
    \vspace{-0.75cm}
		\begin{prooftree}
            \def\defaultHypSeparation{\hskip 6pt}
	    	\scriptsize
			\AxiomC{\vdots}
			\noLine
			\UnaryInfC{$\X[l/i]\seq\Y[l/i],\C$}
			\AxiomC{\vdots}
			\noLine
			\UnaryInfC{$\C,\A,\Z\seq\W,\B$}
			\LeftLabel{(\texttt{hgt})}
			\BinaryInfC{$\A,\X[l/i],\Z\seq\Y[l/i],\W,\B$}
			\AxiomC{\vdots}
			\noLine
			\UnaryInfC{$\X[l/i]\seq\Y[l/i],\C$}
			\AxiomC{\vdots}
			\noLine
			\UnaryInfC{$\C,(\B,l),\Z\seq\W,(\A,l)$}
			\LeftLabel{(\texttt{hgt})}
			\BinaryInfC{$(\B,l),\X[l/i],\Z\seq\Y[l/i],\W,(\A,l)$}
            \LeftLabel{($\seq\,\wto$)}
			\BinaryInfC{$\X[l/i],\Z\seq\Y[l/i],\W,\A\wto\B$}
		\end{prooftree}
	The new applications of (\texttt{Cut}) are admissible by inductive hypothesis for Case 2.2. By Fact \ref{fa:label-replacement}, $\vdash_{\labKDAI}\X,\Z\seq\Y,\W,\A\wto\B$, since $(\X[l/i])[i/l]=\X$, $(\Y[l/i])[j/i]=\X$ and $\Z[i/l]=\Z$, $\W[i/l]=\W$.
	
	
	
	The case where the last inference in the left premise derivation of (\texttt{Cut}) is an application of the labelled version of right-introduction rule for implication is handled similarly.
	
	
	\item Let us consider the following proof:
    \vspace{-0.5cm}
	\begin{prooftree}
		\AxiomC{\vdots}
		\noLine
		\UnaryInfC{$\X\seq\Y,\C$}
		\AxiomC{\vdots}
		\noLine
		\UnaryInfC{$\C,(\A,l),\Z\seq\W$}
        \LeftLabel{($\neg\texttt{lab}\!\seq$)}
		\UnaryInfC{$\C,(\neg\A,l),\Z\seq\W$}
		\LeftLabel{(\texttt{Cut})}
		\BinaryInfC{$(\A,l),\X,\Z\seq\Y,\W$}
	\end{prooftree}
	We can replace it with the following one:
    \vspace{-0.5cm}
	\begin{prooftree}
		\AxiomC{\vdots}
		\noLine
		\UnaryInfC{$\X\seq\Y,\C$}
		\AxiomC{\vdots}
		\noLine
		\UnaryInfC{$\C,(\A,l),\Z\seq\W$}
		\LeftLabel{(\texttt{hgt})}
		\BinaryInfC{$(\A,l)\X,\Z\seq\Y,\W$}
        \LeftLabel{($\neg\texttt{lab}\!\seq$)}
		\UnaryInfC{$(\neg\A,l),\X,\Z\seq\Y,\W$}
	\end{prooftree}
	
	The case where the last inference in the left premise derivation of (\texttt{Cut}) is an application of the left-introduction rule for negation in labelled expression is handled similarly.
	
	\item Let us consider the following proof:
    \vspace{-0.5cm}
	\begin{prooftree}
		\AxiomC{\vdots}
		\noLine
		\UnaryInfC{$\X\seq\Y,\C$}
		\AxiomC{\vdots}
		\noLine
		\UnaryInfC{$\C,\Z\seq\W,(\A,l)$}
        \LeftLabel{($\seq\!\neg\texttt{lab}$)}
		\UnaryInfC{$\C,\Z\seq\W,(\neg\A,l)$}
		\LeftLabel{(\texttt{Cut})}
		\BinaryInfC{$\X,\Z\seq\Y,\W,(\neg\A,l)$}
	\end{prooftree}
	We can replace by it by the following one:
    \vspace{-0.5cm}
	\begin{prooftree}
		\AxiomC{\vdots}
		\noLine
		\UnaryInfC{$\X\seq\Y,\C$}
		\AxiomC{\vdots}
		\noLine
		\UnaryInfC{$\C,\Z\seq\W,(\A,l)$}
		\LeftLabel{(\texttt{hgt})}
		\BinaryInfC{$\X,\Z\seq\Y,\W,(\A,l)$}
        \LeftLabel{($\seq\!\neg\texttt{lab}$)}
		\UnaryInfC{$\X,\Z\seq\Y,\W,(\neg\A,l)$}
	\end{prooftree}
	
	The case where the last inference in the left premise derivation of (\texttt{Cut}) is an application of the right-introduction rule for negation in labelled expression is handled similarly.
	
	\item Let us consider the following proof:
    \vspace{-0.5cm}
	\begin{prooftree}
		\AxiomC{\vdots}
		\noLine
		\UnaryInfC{$\X\seq\Y,\C$}
		\AxiomC{\vdots}
		\noLine
		\UnaryInfC{$\C,(\A,l),\Z\seq\W$}
		\AxiomC{\vdots}
		\noLine
		\UnaryInfC{$\C,(\B,l),\Z\seq\W$}
        \LeftLabel{($\ast\texttt{lab}\!\seq$)}
		\BinaryInfC{$\C,(\A\ast\B,l),\Z\seq\W$}
		\LeftLabel{(\texttt{Cut})}
		\BinaryInfC{$(\A\ast\B,l),\X,\Z\seq\Y,\W$}
	\end{prooftree}
	We can replace it with the following one:
    \vspace{-0.5cm}
	\begin{prooftree}
        \def\defaultHypSeparation{\hskip 6pt}
	    \small
		\AxiomC{\vdots}
		\noLine
		\UnaryInfC{$\X\seq\Y,\C$}
		\AxiomC{\vdots}
		\noLine
		\UnaryInfC{$\C,(\A,l),\Z\seq\W$}
		\LeftLabel{(\texttt{hgt})}
		\BinaryInfC{$(\A,l)\X,\Z\seq\Y,\W$}
		\AxiomC{\vdots}
		\noLine
		\UnaryInfC{$\X\seq\Y,\C$}
		\AxiomC{\vdots}
		\noLine
		\UnaryInfC{$\C,(\B,l),\Z\seq\W$}
		\LeftLabel{(\texttt{hgt})}
		\BinaryInfC{$(\B,l)\X,\Z\seq\Y,\W$}
        \LeftLabel{($\ast\texttt{lab}\!\seq$)}
		\BinaryInfC{$(\A\ast\B,l),\X,\Z\seq\Y,\W$}
	\end{prooftree}
	
	
	The case where the last inference in the left premise derivation of (\texttt{Cut}) is an application of the left-introduction rule for binary connective $\ast$ in labelled expression is handled similarly.
	
	\item Let us consider the following proof:
    \vspace{-0.5cm}
	\begin{prooftree}
		\AxiomC{\vdots}
		\noLine
		\UnaryInfC{$\X\seq\Y,\C$}
		\AxiomC{\vdots}
		\noLine
		\UnaryInfC{$\C,\Z\seq\W,(\A,l),(\B,l)$}
        \LeftLabel{($\seq\!\ast\texttt{lab}$)}
		\UnaryInfC{$\C,\Z\seq\W,(\A\ast\B,l)$}
		\LeftLabel{(\texttt{Cut})}
		\BinaryInfC{$\X,\Z\seq\Y,\W,(\A\ast\B,l)$}
	\end{prooftree}
	We can replace it with the following one:
    \vspace{-0.5cm}
	\begin{prooftree}
		\AxiomC{\vdots}
		\noLine
		\UnaryInfC{$\X\seq\Y,\C$}
		\AxiomC{\vdots}
		\noLine
		\UnaryInfC{$\C,\Z\seq\W,(\A,l),(\B,l)$}
		\LeftLabel{(\texttt{hgt})}
		\BinaryInfC{$\X,\Z\seq\Y,\W,(\A,l),(\B,l)$}
        \LeftLabel{($\seq\!\ast\texttt{lab}$)}
		\UnaryInfC{$\X,\Z\seq\Y,\W,(\A\ast\B,l)$}
	\end{prooftree}
	
	
	The case where the last inference in the left premise derivation of (\texttt{Cut}) is an application of the right-introduction rule for binary connective $\ast$ in labelled expression is handled similarly.
	
\end{itemize}

\end{proof}

\subsection{Cut admissibility for $\KDAI$}

The sequents of $\KDAI$ employs only standard formulas, $\For$.

\begin{tw}\label{th:cut_admiss_KDAI}
	The cut rule is admissible in $\KDAI$:
	\begin{prooftree}
		\AxiomC{$\X\seq\Y,\A$}
		\AxiomC{$\A,\Z\seq\W$}
		\LeftLabel{(\texttt{Cut})}
		\BinaryInfC{$\X,\Z\seq\Y,\W$}
	\end{prooftree}
	where $\A\in\For$ and $\X,\Y,\Z,\W\in\powerset_{\sf fin}(\For)$.
\end{tw}

\begin{proof}
We proceed by the double induction on the complexity of a cut formula and the sum of heights of the cut rule premises. 

\vspace{0.2cm}

\n \textbf{Case A}: At least one premise is axiomatic. Without loss of generality, suppose that this is the left premise. We distinguish two possibilities: (a) the cut formula is active, and (b) the cut formula is parametric.

Possibility (a). We have the following proof:
\vspace{-0.25cm}
\begin{prooftree}
	\AxiomC{$\A,\X\seq\Y,\A$}
	\AxiomC{\vdots}
	\noLine
	\UnaryInfC{$\A,\Z\seq\W$}
	\LeftLabel{(\texttt{Cut})}
	\BinaryInfC{$\A,\X,\Z\seq\Y,\W$}
\end{prooftree}
Then, $\vdash_{\KDAI}\A,\X,\Z\seq\Y,\W$, since $\vdash_{\KDAI}\A,\Z\seq\W$ and (\texttt{W}) is admissible.

Possibility (b). We have the following proof:
\vspace{-0.25cm}
\begin{prooftree}
	\AxiomC{$\B,\X\seq\Y,\B,\A$}
	\AxiomC{\vdots}
	\noLine
	\UnaryInfC{$\A,\Z\seq\W$}
	\LeftLabel{(\texttt{Cut})}
	\BinaryInfC{$\B,\X,\Z\seq\Y,\W,\B$}
\end{prooftree}
By (\texttt{Ax}), $\vdash_{\KDAI}\B,\X,\Z\seq\Y,\W,\B$.


\vspace{0.2cm}

\n \textbf{Case B}: The cut formula is principal in both premises. We consider only the cases involving implication. 

\begin{itemize}
	
	\item Suppose that $\var(\B)\subseteq\var(\A)$. Let us consider the following proof:
    \vspace{-0.5cm}
	\begin{prooftree}
		\AxiomC{\vdots}
		\noLine
		\UnaryInfC{$\A,\X\seq\Y,\B$}
        \LeftLabel{($\seq\,\wto\texttt{1}$)}
		\UnaryInfC{$\X\seq\Y,\A\wto\B$}
		\AxiomC{\vdots}
		\noLine
		\UnaryInfC{$\Z\seq\W,\A$}
		\AxiomC{\vdots}
		\noLine
		\UnaryInfC{$\B,\Z\seq\W$}
        \LeftLabel{($\wto\,\seq$)}
		\BinaryInfC{$\A\wto\B,\Z\seq\W$}
		\LeftLabel{(\texttt{Cut})}
		\BinaryInfC{$\X,\Z\seq\Y,\W$}
	\end{prooftree}
	We can replace it with the following proof:
    \vspace{-0.5cm}
	\begin{prooftree}
		\AxiomC{\vdots}
		\noLine
		\UnaryInfC{$\Z\seq\W,\A$}    
		\AxiomC{\vdots}
		\noLine
		\UnaryInfC{$\A,\X\seq\Y,\B$}
		\LeftLabel{(\texttt{hgt})}
		\BinaryInfC{$\X,\Z\seq\Y,\W,\B$}
		\AxiomC{\vdots}
		\noLine
		\UnaryInfC{$\B,\Z\seq\W$}
		\LeftLabel{(\texttt{cmp})}
		\BinaryInfC{$\X,\Z\seq\Y,\W$}
	\end{prooftree}
	
	\item Suppose that $\var(\B)\subseteq\var(\C)$ and $\var(\E)\subseteq\var(\A)$. Let us consider the following proof:
    \vspace{-0.5cm}
	\begin{prooftree}
        \def\defaultHypSeparation{\hskip 6pt}
	    \scriptsize
		\AxiomC{\vdots}
		\noLine
		\UnaryInfC{$\A,\X\seq\Y,\B$}
		\AxiomC{\vdots}
		\noLine
		\UnaryInfC{$\X\seq\Y,\D\wto\C$}
		\AxiomC{\vdots}
		\noLine
		\UnaryInfC{$\X\seq\Y,\E\wto\D$}
        \LeftLabel{($\seq\,\wto\texttt{2}$)}
		\TrinaryInfC{$\X\seq\Y,\A\wto\B$}
		\AxiomC{\vdots}
		\noLine
		\UnaryInfC{$\Z\seq\W,\A$}
		\AxiomC{\vdots}
		\noLine
		\UnaryInfC{$\B,\Z\seq\W$}
        \LeftLabel{($\wto\,\seq$)}
		\BinaryInfC{$\A\wto\B,\Z\seq\W$}
		\LeftLabel{(\texttt{Cut})}
		\BinaryInfC{$\X,\Z\seq\Y,\W$}
	\end{prooftree}
	We use the same transformation as above. The derivations of $\X\seq\Y,\D\wto\C$ and $\X\seq\Y,\E\wto\D$ can be omitted. We obtain the following derivation:
    \vspace{-0.5cm}
	\begin{prooftree}
		\AxiomC{\vdots}
		\noLine
		\UnaryInfC{$\Z\seq\W,\A$}    
		\AxiomC{\vdots}
		\noLine
		\UnaryInfC{$\A,\X\seq\Y,\B$}
		\LeftLabel{(\texttt{hgt})}
		\BinaryInfC{$\X,\Z\seq\Y,\W,\B$}
		\AxiomC{\vdots}
		\noLine
		\UnaryInfC{$\B,\Z\seq\W$}
		\LeftLabel{(\texttt{cmp})}
		\BinaryInfC{$\X,\Z\seq\Y,\W$}
	\end{prooftree}
	
	\item Suppose that $\var(\B)\subseteq\var(\C)\cup\var(\D)$. Let us consider the following proof:
    \vspace{-0.5cm}
	\begin{prooftree}
    \def\defaultHypSeparation{\hskip 6pt}
	    \scriptsize
		\AxiomC{\vdots}
		\noLine
		\UnaryInfC{$\A,\X\seq\Y,\B$}
		\AxiomC{\vdots}
		\noLine
		\UnaryInfC{$\X\seq\Y,\A\wto\C$}
		\AxiomC{\vdots}
		\noLine
		\UnaryInfC{$\X\seq\Y,\A\wto\D$}
        \LeftLabel{($\seq\,\wto\texttt{3}$)}
		\TrinaryInfC{$\X\seq\Y,\A\wto\B$}
		\AxiomC{\vdots}
		\noLine
		\UnaryInfC{$\Z\seq\W,\A$}
		\AxiomC{\vdots}
		\noLine
		\UnaryInfC{$\B,\Z\seq\W$}
        \LeftLabel{($\wto\,\seq$)}
		\BinaryInfC{$\A\wto\B,\Z\seq\W$}
		\LeftLabel{(\texttt{Cut})}
		\BinaryInfC{$\X,\Z\seq\Y,\W$}
	\end{prooftree}
	Again, we use the same transformation as above. The derivations of $\X\seq\Y,\A\wto\C$ and $\X\seq\Y,\A\wto\D$ can be omitted. Cut is eliminated by using the same transformation of the previous point.
	
	
\end{itemize}

\n \textbf{Case C}: We consider only the cases involving implication. 

\begin{itemize}
	
	\item Let us consider the following proof:
    \vspace{-0.5cm}
	\begin{prooftree}
		\AxiomC{\vdots}
		\noLine
		\UnaryInfC{$\X\seq\Y,\C$}
		\AxiomC{\vdots}
		\noLine
		\UnaryInfC{$\C,\Z\seq\W,\A$}
		\AxiomC{\vdots}
		\noLine
		\UnaryInfC{$\C,\B,\Z\seq\W$}
        \LeftLabel{($\wto\,\seq$)}
		\BinaryInfC{$\C,\A\wto\B,\Z\seq\W$}
		\LeftLabel{(\texttt{Cut})}
		\BinaryInfC{$\A\wto\B,\X,\Z\seq\Y,\W$}
	\end{prooftree}
	We can replace it with the following one:
    \vspace{-0.5cm}
	\begin{prooftree}
    \def\defaultHypSeparation{\hskip 6pt}
	    \small
		\AxiomC{\vdots}
		\noLine
		\UnaryInfC{$\X\seq\Y,\C$}
		\AxiomC{\vdots}
		\noLine
		\UnaryInfC{$\C,\Z\seq\W,\A$}
		\LeftLabel{(\texttt{hgt})}
		\BinaryInfC{$\X,\Z\seq\Y,\W,\A$}
		\AxiomC{\vdots}
		\noLine
		\UnaryInfC{$\X\seq\Y,\C$}
		\AxiomC{\vdots}
		\noLine
		\UnaryInfC{$\C,\B,\Z\seq\W$}
		\LeftLabel{(\texttt{hgt})}
		\BinaryInfC{$\B,\X,\Z\seq\Y,\W$}
        \LeftLabel{($\wto\,\seq$)}
		\BinaryInfC{$\A\wto\B,\X,\Z\seq\Y,\W$}
	\end{prooftree}
	
	\item Let us consider the following proof:
    \vspace{-0.5cm}
	\begin{prooftree}
		\AxiomC{\vdots}
		\noLine
		\UnaryInfC{$\X\seq\Y,\C,\A$}
		\AxiomC{\vdots}
		\noLine
		\UnaryInfC{$\B,\X\seq\Y,\C$}
        \LeftLabel{($\wto\,\seq$)}
		\BinaryInfC{$\A\wto\B,\X\seq\Y,\C$}
		\AxiomC{\vdots}
		\noLine
		\UnaryInfC{$\C,\Z\seq\W$}
		\LeftLabel{(\texttt{Cut})}
		\BinaryInfC{$\A\wto\B,\X,\Z\seq\Y,\W$}
	\end{prooftree}
	We can replace it with the following one:
    \vspace{-0.5cm}
	\begin{prooftree}
        \def\defaultHypSeparation{\hskip 6pt}
	    \small
		\AxiomC{\vdots}
		\noLine
		\UnaryInfC{$\X\seq\Y,\C,\A$}
		\AxiomC{\vdots}
		\noLine
		\UnaryInfC{$\C,\Z\seq\W$}
		\LeftLabel{(\texttt{hgt})}
		\BinaryInfC{$\X,\Z\seq\Y,\W,\A$}
		\AxiomC{\vdots}
		\noLine
		\UnaryInfC{$\B,\X\seq\Y,\C$}
		\AxiomC{\vdots}
		\noLine
		\UnaryInfC{$\C,\Z\seq\W$}
		\LeftLabel{(\texttt{hgt})}
		\BinaryInfC{$\B,\X,\Z\seq\Y,\W$}
        \LeftLabel{($\wto\,\seq$)}
		\BinaryInfC{$\A\wto\B,\X,\Z\seq\Y,\W$}
	\end{prooftree}
	
	\item Suppose that $\var(\B)\subseteq\var(\A)$. Let us consider the following proof:
    \vspace{-0.5cm}
	\begin{prooftree}
		\AxiomC{\vdots}
		\noLine
		\UnaryInfC{$\X\seq\Y,\C$}
		\AxiomC{\vdots}
		\noLine
		\UnaryInfC{$\C,\A,\Z\seq\W,\B$}
        \LeftLabel{($\seq\,\wto\texttt{1}$)}
		\UnaryInfC{$\C,\Z\seq\W,\A\wto\B$}
		\LeftLabel{(\texttt{Cut})}
		\BinaryInfC{$\X,\Z\seq\Y,\W,\A\wto\B$}
	\end{prooftree}
	We can replace it with the following one:
    \vspace{-0.5cm}
	\begin{prooftree}
		\AxiomC{\vdots}
		\noLine
		\UnaryInfC{$\X\seq\Y,\C$}
		\AxiomC{\vdots}
		\noLine
		\UnaryInfC{$\C,\A,\Z\seq\W,\B$}
		\LeftLabel{(\texttt{hgt})}
		\BinaryInfC{$\A,\X,\Z\seq\Y,\W,\B$}
        \LeftLabel{($\seq\,\wto\texttt{1}$)}
		\UnaryInfC{$\X,\Z\seq\Y,\W,\A\wto\B$}
	\end{prooftree}
	
	\item Suppose that $\var(\B)\subseteq\var(\A)$. Let us consider the following proof:
    \vspace{-0.5cm}
	\begin{prooftree}
		\AxiomC{\vdots}
		\noLine
		\UnaryInfC{$\A,\X\seq\Y,\B,\C$}
        \LeftLabel{($\seq\,\wto\texttt{1}$)}
		\UnaryInfC{$\X\seq\Y,\A\wto\B,\C$}
		\AxiomC{\vdots}
		\noLine
		\UnaryInfC{$\C,\Z\seq\W$}
		\LeftLabel{(\texttt{Cut})}
		\BinaryInfC{$\X,\Z\seq\Y,\W,\A\wto\B$}
	\end{prooftree}
	We can replace it with the following one:
    \vspace{-0.5cm}
	\begin{prooftree}
		\AxiomC{\vdots}
		\noLine
		\UnaryInfC{$\A,\X\seq\Y,\B,\C$}
		\AxiomC{\vdots}
		\noLine
		\UnaryInfC{$\C,\Z\seq\W$}
		\LeftLabel{(\texttt{hgt})}
		\BinaryInfC{$\A,\X,\Z\seq\Y,\W,\B$}
        \LeftLabel{($\seq\,\wto\texttt{1}$)}
		\UnaryInfC{$\X,\Z\seq\Y,\W,\A\wto\B$}
	\end{prooftree}
	
	\item Suppose that $\var(\B)\subseteq\var(\C)$ and $\var(\E)\subseteq\var(\A)$. Let us consider the following proof:
    \vspace{-0.5cm}
	\begin{prooftree}
        \def\defaultHypSeparation{\hskip 6pt}
	    \footnotesize
		\AxiomC{\vdots}
		\noLine
		\UnaryInfC{$\X\seq\Y,\F$}
		\AxiomC{\vdots}
		\noLine
		\UnaryInfC{$\F,\A,\Z\seq\W,\B$}
		\AxiomC{\vdots}
		\noLine
		\UnaryInfC{$\F,\Z\seq\W,\D\wto\C$}
		\AxiomC{\vdots}
		\noLine
		\UnaryInfC{$\F,\Z\seq\W,\E\wto\D$}
        \LeftLabel{($\seq\,\wto\texttt{2}$)}
		\TrinaryInfC{$\F,\W\seq\Z,\A\wto\B$}
		\LeftLabel{(\texttt{Cut})}
		\BinaryInfC{$\X,\Z\seq\Y,\W,\A\wto\B$}
	\end{prooftree}
	We can replace it with the following one:
    \vspace{-0.5cm}
	\begin{prooftree}
		\def\defaultHypSeparation{\hskip 2pt}
	    \tiny
		\AxiomC{\vdots}
		\noLine
		\UnaryInfC{$\X\seq\Y,\F$}
		\AxiomC{\vdots}
		\noLine
		\UnaryInfC{$\F,\A,\Z\seq\W,\B$}
		\LeftLabel{(\texttt{hgt})}
		\BinaryInfC{$\A,\X,\Z\seq\Y,\W,\B$}
		\AxiomC{\vdots}
		\noLine
		\UnaryInfC{$\X\seq\Y,\F$}
		\AxiomC{\vdots}
		\noLine
		\UnaryInfC{$\F,\Z\seq\W,\D\wto\C$}
		\LeftLabel{(\texttt{hgt})}
		\BinaryInfC{$\X,\Z\seq\Y,\W,\D\wto\C$}
		\AxiomC{\vdots}
		\noLine
		\UnaryInfC{$\X\seq\Y,\F$}
		\AxiomC{\vdots}
		\noLine
		\UnaryInfC{$\F,\Z\seq\W,\E\wto\D$}
		\LeftLabel{(\texttt{hgt})}
		\BinaryInfC{$\X,\Z\seq\Y,\W,\E\wto\D$}
        \LeftLabel{($\seq\,\wto\texttt{2}$)}
		\TrinaryInfC{$\X,\Z\seq\Y,\W,\A\wto\B$}
	\end{prooftree}
	
	\item Suppose that $\var(\B)\subseteq\var(\C)$ and $\var(\E)\subseteq\var(\A)$. Let us consider the following proof:
    \vspace{-0.5cm}
	\begin{prooftree}
    \def\defaultHypSeparation{\hskip 6pt}
	    \small
		\AxiomC{\vdots}
		\noLine
		\UnaryInfC{$\A,\X\seq\Y,\B,\F$}
		\AxiomC{\vdots}
		\noLine
		\UnaryInfC{$\X\seq\Y,\D\wto\C,\F$}
		\AxiomC{\vdots}
		\noLine
		\UnaryInfC{$\X\seq\Y,\E\wto\D,\F$}
        \LeftLabel{($\seq\,\wto\texttt{2}$)}
		\TrinaryInfC{$\X\seq\Y,\A\wto\B,\F$}
		\AxiomC{\vdots}
		\noLine
		\UnaryInfC{$\F,\X\seq\Y$}
		\LeftLabel{(\texttt{Cut})}
		\BinaryInfC{$\X,\Z\seq\Y,\W,\A\wto\B$}
	\end{prooftree}
	We perform a transformation similar to that in the previous step.
	
	\item Suppose that $\var(\B)\subseteq\var(\C)\cup\var(\D)$. Let us consider the following proof:
    \vspace{-0.5cm}
	\begin{prooftree}
    \def\defaultHypSeparation{\hskip 2pt}
	    \footnotesize
		\AxiomC{\vdots}
		\noLine
		\UnaryInfC{$\X\seq\Y,\E$}
		\AxiomC{\vdots}
		\noLine
		\UnaryInfC{$\E,\A,\Z\seq\W,\B$}
		\AxiomC{\vdots}
		\noLine
		\UnaryInfC{$\E,\Z\seq\W,\A\wto\C$}
		\AxiomC{\vdots}
		\noLine
		\UnaryInfC{$\E,\Z\seq\W,\A\wto\D$}
        \LeftLabel{($\seq\,\wto\texttt{2}$)}
		\TrinaryInfC{$\E,\Z\seq\W,\A\wto\B$}
		\LeftLabel{(\texttt{Cut})}
		\BinaryInfC{$\X,\Z\seq\Y,\W,\A\wto\B$}
	\end{prooftree}
	We can replace it with the following one:
    \vspace{-0.5cm}
	\begin{prooftree}
		\def\defaultHypSeparation{\hskip 2pt}
	    \tiny
		\AxiomC{\vdots}
		\noLine
		\UnaryInfC{$\X\seq\Y,\E$}
		\AxiomC{\vdots}
		\noLine
		\UnaryInfC{$\E,\A,\Z\seq\W,\B$}
		\LeftLabel{(\texttt{hgt})}
		\BinaryInfC{$\A,\X,\Z\seq\Y,\W,\B$}
		\AxiomC{\vdots}
		\noLine
		\UnaryInfC{$\X\seq\Y,\E$}
		\AxiomC{\vdots}
		\noLine
		\UnaryInfC{$\E,\Z\seq\W,\A\wto\C$}
		\LeftLabel{(\texttt{hgt})}
		\BinaryInfC{$\X,\Z\seq\Y,\W,\A\wto\D$}
		\AxiomC{\vdots}
		\noLine
		\UnaryInfC{$\X\seq\Y,\E$}
		\AxiomC{\vdots}
		\noLine
		\UnaryInfC{$\E,\Z\seq\W,\E\wto\D$}
		\LeftLabel{(\texttt{hgt})}
		\BinaryInfC{$\X,\Z\seq\Y,\W,\E\wto\D$}
        \LeftLabel{($\seq\,\wto\texttt{2}$)}
		\TrinaryInfC{$\X,\Z\seq\Y,\W,\A\wto\B$}
	\end{prooftree}
	
	\item Suppose that $\var(\B)\subseteq\var(\C)\cup\var(\D)$. Let us consider the following proof:
    \vspace{-0.5cm}
	\begin{prooftree}
    \def\defaultHypSeparation{\hskip 4pt}
	    \small
		\AxiomC{\vdots}
		\noLine
		\UnaryInfC{$\A,\X\seq\Y,\B,\E$}
		\AxiomC{\vdots}
		\noLine
		\UnaryInfC{$\X\seq\Y,\A\wto\C,\E$}
		\AxiomC{\vdots}
		\noLine
		\UnaryInfC{$\X\seq\Y,\A\wto\D,\E$}
        \LeftLabel{($\seq\,\wto\texttt{3}$)}
		\TrinaryInfC{$\X\seq\Y,\A\wto\B,\E$}
		\AxiomC{\vdots}
		\noLine
		\UnaryInfC{$\E,\Z\seq\W$}
		\LeftLabel{(\texttt{Cut})}
		\BinaryInfC{$\X,\Z\seq\Y,\W,\A\wto\B$}
	\end{prooftree}
	We perform a transformation similar to that in the previous step.
	
\end{itemize}

\end{proof}

\section{Soundness and completeness}



We now turn to establishing the adequacy of the calculi under consideration. We first prove the completeness of $\KDAI$ in a purely syntactic way, passing through the completeness of $\DAI$ in Epstein's axiomatization. Next, we establish the completeness of $\relKDAI$ and $\labKDAI$ not by using a Henkin-style construction, but via some rewriting techniques that allow us to employ the completeness of $\KDAI$. 

\subsection{Adequacy of $\KDAI$}

This is the system with the most straightforward adequacy proof among the three sequent calculi considered since it shares the same language for which the models for $\DAI$ have been devised.

\begin{tw}\label{th:KDAI_completeness}
For every $\X,\Y\in\powerset_{\sf fin}(\For)$, $\vdash_{\KDAI}\X\seq\Y$ iff $\X\models_{\DAI}\Y$.
\end{tw}
\begin{proof}
Soundness is proved by routine checking. For completeness, we show that all the axioms of $\DAI$ are derivable in $\KDAI$, and the rules of the former are admissible in the latter. It is obvious that the axioms (\texttt{CL1-3}) are derivable using the rules for Boolean connectives. Similarly, (\texttt{MD}) is admissible since we also have an admissible cut (Theorem \ref{th:cut_admiss_KDAI}).

For simplicity we are going to employ standard rules for material implication $\to$, which are clearly derivable using the primitive rules for Boolean connectives.
	
Consider (\texttt{I0}). We need to prove that $\seq(\A\wto\B)\to((\A\to\B)\wedge(\A\wto(\B\wto\B)))$ and $\seq((\A\to\B)\wedge(\A\wto(\B\wto\B)))\to(\A\wto\B)$ are derivable. For the former, consider the tree:
\begin{prooftree}
    \def\defaultHypSeparation{\hskip 4pt}
	\small
    \AxiomC{$\A\seq\B,\A$}
    \AxiomC{$\B,\A\seq\B$}
    \LeftLabel{$(\wto\,\seq)$}
    \BinaryInfC{$\A\wto\B,\A\seq\B$}
    \UnaryInfC{$\A\wto\B\seq\A\to\B$}
    
    \AxiomC{$\B,\A,\A\wto\B\seq\B$}
    \LeftLabel{$(\seq\,\wto\!\texttt{1})$}
    \UnaryInfC{$\A,\A\wto\B\seq\B\wto\B$}
    \AxiomC{$\A\wto\B\seq\A\wto\B$}
    \LeftLabel{$(\seq\,\wto\!\texttt{3})$}
    \BinaryInfC{$\A\wto\B\seq\A\wto(\B\wto\B)$}
    \BinaryInfC{$(\A\wto\B)\seq((\A\to\B)\wedge(\A\wto(\B\wto\B)))$}
    \UnaryInfC{$\seq(\A\wto\B)\to((\A\to\B)\wedge(\A\wto(\B\wto\B)))$}
\end{prooftree}
For the remaining sequent, observe that $\A,\A\to\B,\A\wto(\B\wto\B)\seq\B$ is derivable in one passage using $(\wto\,\seq)$, $\A\to\B,\A\wto(\B\wto\B)\seq\A\wto(\B\wto\B)$ is an axiom and $\A\to\B,\A\wto(\B\wto\B)\seq\A\wto\A$ is derivable with $(\seq\,\wto\!\texttt{1})$. Since $\var(\B\wto\B)\subset\var(\B)\cup\var(\A)$, we can apply $(\seq\,\wto\!\texttt{3})$:
\begin{prooftree}
    \AxiomC{\vdots}
    \LeftLabel{$(\seq\,\wto\!\texttt{3})$}
    \UnaryInfC{$\A\to\B,\A\wto(\B\wto\B)\seq\A\wto\B$}
    \UnaryInfC{$(\A\to\B)\wedge(\A\wto(\B\wto\B))\seq\A\wto\B$}
    \UnaryInfC{$\seq((\A\to\B)\wedge(\A\wto(\B\wto\B)))\to(\A\wto\B)$}
\end{prooftree}

Next consider (\texttt{DAI1}). We aim to use ($\seq\,\wto\!\texttt{2}$) to prove $\A\wto(\B\wto\B),\B\wto(\C\wto\C)\seq\A\wto(\C\wto\C)$. Let us derive the premises of such a rule. The first is:
\begin{prooftree}
	\AxiomC{$\C,\A,\A\wto(\B\wto\B),\B\wto(\C\wto\C)\seq\C$}
	\LeftLabel{$(\seq\,\wto\!\texttt{1})$}
	\UnaryInfC{$\A,\A\wto(\B\wto\B),\B\wto(\C\wto\C)\seq\C\wto\C$}
\end{prooftree}

\n The second premise $\A\wto(\B\wto\B),\B\wto(\C\wto\C)\seq(\B\wto\B)\wto(\C\wto\C)$ can be proved using ($\seq\,\wto\!\texttt{2}$) to combine these derivable trees and the axiom $\A\wto(\B\wto\B),\B\wto(\C\wto\C)\seq\B\wto(\C\wto\C)$:
\begin{prooftree}
	\AxiomC{$\C,\B\wto\B,\A\wto(\B\wto\B),\B\wto(\C\wto\C)\seq\chi$}
	\LeftLabel{$(\seq\,\wto\!\texttt{1})$}
	\UnaryInfC{$\B\wto\B,\A\wto(\B\wto\B),\B\wto(\C\wto\C)\seq\C\wto\C$}
\end{prooftree}
\begin{prooftree}
	\AxiomC{$\chi\wto\chi,\A\wto(\B\wto\B),\B\wto(\C\wto\C)\seq\C\wto\C$}
	\LeftLabel{$(\seq\,\wto\!\texttt{1})$}
	\UnaryInfC{$\A\wto(\B\wto\B),\B\wto(\C\wto\C)\seq(\C\wto\C)\wto(\C\wto\C)$}
\end{prooftree}

\n The third premise is the axiom $\A\wto(\B\wto\B),\B\wto(\C\wto\C)\seq\A\wto(\B\wto\B)$, hence by ($\seq\,\wto\!\texttt{2}$):
\begin{prooftree}
	\AxiomC{\vdots}
	\LeftLabel{$(\seq\,\wto\!\texttt{2})$}
	\UnaryInfC{$\A\wto(\B\wto\B),\B\wto(\C\wto\C)\seq\A\wto(\C\wto\C)$}
	\UnaryInfC{$(\A\wto(\B\wto\B))\wedge(\B\wto(\C\wto\C))\seq\A\wto(\C\wto\C)$}
	\UnaryInfC{$\seq((\A\wto(\B\wto\B))\wedge(\B\wto(\C\wto\C)))\to(\A\wto(\C\wto\C))$}
\end{prooftree}

For (\texttt{MP}), it is admissible by the following proof:
\begin{prooftree}
	\AxiomC{\vdots}
	\noLine
	\UnaryInfC{$\seq\A\wto\B$}
	\AxiomC{\vdots}
	\noLine
	\UnaryInfC{$\seq\A$}
	\AxiomC{$\A\seq\B,\A$}
	\AxiomC{$\B,\A\seq\B$}
	\LeftLabel{$(\wto\,\seq)$}
	\BinaryInfC{$\A,\A\wto\B\seq\B$}
	\LeftLabel{(\texttt{Cut})}
	\BinaryInfC{$\A\wto\B\seq\B$}
	\LeftLabel{(\texttt{Cut})}
	\BinaryInfC{$\seq\B$}
\end{prooftree}

The remaining axioms are easy to check.
\end{proof}

\subsection{Adequacy of $\relKDAI$}

By $\DAI_1$-models, we mean the relating models for the language $\relEx$, which are those models behaving according to the semantic clauses described in Subsection \ref{sub:relKDAI} about $\relKDAI$. Such models can evaluate pairs $(\A,\B)$.

\begin{lm}\label{lm:eq_DAI_DAI1}
	Let $\M=\langle\ev,\RW\rangle$ and $\M_1=\langle\ev,\RW\rangle$ be respectively a $\DAI$-r-model and a $\DAI_1$-r-model that shares the same valuation function and the same relation. Let $\tau:\relEx\to\For$ be defined as $\tau(\A)=\A$ when $\A\in\For$, $\tau((\A,\B))=\A\wto(\B\wto\B)$ when $(\A,\B)\in\Rel$. For $\alpha\in\relEx$, $\M_1\models\alpha$ iff $\M\models\tau(\alpha)$.
\end{lm}
\begin{proof}
	The proof is immediate for $\A\in\For$, since the two semantics share the clauses for connectives and the models coincide on $\ev$ and $\RW$. The claim holds for $(\A,\B)\in\Rel$ because $\M_1\models(\A,\B)$ iff $\M_1\models\A\wto(\B\wto\B)$, since the respective semantic clauses are identical.
\end{proof}
\n Notice that the seeming lack of recursivity in the definition of $\tau$ is not a problem, since pairs belonging $\Rel$ cannot be embedded into other formulas using connectives.

\begin{lm}\label{lm:relK_inclusion_in_syntax}
	For $\A,\B\in\For$, if $\var(\B)\subseteq\var(\A)$ then $\X\vdash_{\relKDAI}\seq\Y,(\A,\B)$.
\end{lm}
\begin{proof}
	By simultaneous induction on the complexity of $\A$ and $\B$, under the assumption that $\var(\B)\subseteq\var(\A)$. For the sake of readability we are going to omit the contexts; the proper claim can be then obtained by weakening.
	
	Suppose $\A=p$ for some propositional variable. If $\B$ is also a variable, by $\var(\B)\subseteq\var(\A)$ it must be $\B=p$. By (\texttt{Ref}) $\seq(p,p)$ is provable. 
	
	For the first inductive step, suppose the claim holds for formulas up to the complexity of $\B$. If $\var(\neg\B)\subseteq\var(p)$, then $\var(\B)=\var(\neg\B)=\{p\}$. By induction hypothesis, $\seq(p,\B)$ is derivable, so by ($\seq \texttt{rel}\neg$) $\seq(p,\neg\B)$ is derivable as well. If $\C$ and $\xi$ have lower complexity than $\B$, let $\var(\C\ast\xi)\subseteq\var(p)$, then $\var(\C)=\var(\xi)=\{p\}$. By induction hypothesis, $\seq(p,\C)$ and $\seq(p,\xi)$ are derivable, so by ($\seq \texttt{rel}\ast$) $\seq(p,\C\ast\xi)$ is derivable as well.
	
	For the second inductive step, suppose the claim holds for formulas up to the complexity of $\A$. Suppose $\B=p$ for some propositional variable. If $\C$ and $\xi$ have lower complexity than $\A$, let $\var(p)\subseteq\var(\C\ast\xi)$, that is $p\in\var(\C)$ or $p\in\var(\xi)$. By induction hypothesis, $\seq(\C,p)$ or $\seq(\xi,p)$ are derivable, so by ($\seq \ast\texttt{rel}$) $\seq(\C\ast\xi,p)$ is derivable as well. A similar reasoning holds in the case $\var(p)\subseteq\var(\neg\A)$, by using ($\seq \neg\texttt{rel}$). 
	
	Now assume the further inductive hypothesis that the claim holds for formulas up to the complexity of $\B$. If $\C$ and $\xi$ have lower complexity than $\B$, let $\var(\C\ast\xi)\subseteq\var(\A)$, then $\var(\C)\subseteq\var(\A)$ and $\var(\xi)\subseteq\var(\A)$. By induction hypothesis, $\seq(\A,\C)$ and $\seq(\A,\xi)$ are derivable, so by ($\seq \texttt{rel}\ast$) $\seq(\A,\C\ast\xi)$ is derivable as well. Finally the case for $\var(\neg\B)\subseteq\var(\neg\C)$ is handled similarly, using ($\seq \texttt{rel}\neg$).
\end{proof}

\begin{lm}\label{lm:relKDAI_provable_seq}
	The following sequents are derivable in $\relKDAI$:
	\begin{itemize}		
		\item[1.] $\A\wto\B,\X\seq\Y,(\A,\B)$
		
		\item[2.]
		$(\A,\B),\X\seq\Y,\A\wto(\B\wto\B)$
		
		\item[3.] $\A\wto(\B\wto\B),\X\seq\Y,(\A,\B)$
	\end{itemize}
\end{lm}
\begin{proof}
	\n For 1:
	\begin{prooftree}
		\AxiomC{$(\A,\B),\X\seq\Y,(\A,\B),\A$}
		\AxiomC{$\B,(\A,\B),\X\seq\Y,(\A,\B)$}
        \LeftLabel{($\wto\,\seq$)}
		\BinaryInfC{$\A\wto\B,\X\seq\Y,(\A,\B)$}
	\end{prooftree}
	
	\n For 2: Let $\mathcal{D}$ be the following derivation:
    	\begin{prooftree}
        \def\defaultHypSeparation{\hskip 2pt}
		\AxiomC{$\B,\A,(\A,\B),\X\seq\Y,\B$}
		\AxiomC{$\A,(\A,\B),\X\seq\Y,\B,(\B,\B)$}
        \LeftLabel{($\seq\,\wto$)}
		\BinaryInfC{$\A,(\A,\B),\X\seq\Y,\B\wto\B$}
		\end{prooftree}
    Then:
	\begin{prooftree}
        \def\defaultHypSeparation{\hskip 4pt}
		\small
		\AxiomC{$\mathcal{D}$}
		\AxiomC{$(\A,\B),\X\seq\Y,(\A,\B)$}
		\AxiomC{$(\A,\B),\X\seq\Y,(\A,\B)$}
        \LeftLabel{($\seq\texttt{rel}\wto$)}
		\BinaryInfC{$(\A,\B),\X\seq\Y,(\A,\B\wto\B)$}
        \LeftLabel{($\seq\,\wto$)}
		\BinaryInfC{$(\A,\B),\X\seq\Y,\A\wto(\B\wto\B)$}
	\end{prooftree}
	
	\n For 3:	
	
	\begin{prooftree}
		\AxiomC{$(\A,\B),\X\seq\Y,(\A,\B),\A$}
		\AxiomC{$\B\wto\B,(\A,\B),\X\seq\Y,(\A,\B)$}
        \LeftLabel{($\wto\,\seq$)}
		\BinaryInfC{$\A\wto(\B\wto\B),\X\seq\Y,(\A,\B)$}
	\end{prooftree}	
\end{proof}

The next is the key lemma to prove the main theorem.

\begin{lm}\label{lm:KDAI_implies_RelDAI}
	For every $\X,\Y\in\powerset_{\sf fin}(\For)$, $\vdash_{\KDAI}\X\seq\Y$ implies $\vdash_{\relKDAI}\X\seq\Y$.
\end{lm}
\begin{proof}
	In this prove we compare the two calculi, which possess homonimous rules. In order to discriminate between which rule we are referring to, we adopt the following convention: if (\texttt{rule}) is a rule with the same name in both systems, by \textbf{K}:(\texttt{rule}) we denote the rule in $\KDAI$, while by \textbf{rel}:(\texttt{rule}) we denote the rule in $\relKDAI$.
	
	Since the axiom \textbf{K}:(\texttt{Ax}) is just a subcase of \textbf{rel}:(\texttt{Ax}), all we need to prove is that the rules of $\KDAI$ are admissible in $\relKDAI$. The rules for Boolean connectives are shared between the two systems.
	
	For \textbf{K}:($\wto\,\seq$):
	\begin{prooftree}
		\AxiomC{\vdots}
		\noLine
		\UnaryInfC{$\X \seq \Y,\A$}
		\LeftLabel{(\texttt{W})}
		\UnaryInfC{$(\A,\B),\X \seq \Y,\A$}
		\AxiomC{\vdots}
		\noLine
		\UnaryInfC{$\B,\X \seq \Y$}
		\LeftLabel{(\texttt{W})}
		\UnaryInfC{$(\A,\B),\B,\X \seq \Y$}
		\LeftLabel{\textbf{rel}:($\wto\,\seq$)}
		\BinaryInfC{$\A\wto\B,\X \seq \Y$}
	\end{prooftree}
	
	For \textbf{K}:($\seq\,\wto\!\texttt{1}$), when $\var(\B)\subseteq\var(\A)$:
	\begin{prooftree}
		\AxiomC{\vdots}
		\noLine
		\UnaryInfC{$\A,\X\seq \Y,\B$}
		\AxiomC{\vdots}
		\noLine
		\UnaryInfC{$\X\seq\Y,(\A,\B)$}
		\LeftLabel{\textbf{rel}:($\seq\,\wto\!\,$)}
		\BinaryInfC{$\X \seq \Y,\A\wto\B$}
	\end{prooftree}
	where the left node is given by the premises of the rule, while the right node is provable from the assumption on variables by Lemma \ref{lm:relK_inclusion_in_syntax}.
	
	For \textbf{K}:($\seq\,\wto\!\texttt{2}$), let $\var(\B)\subseteq\var(\C)$ and $\var(\E)\subseteq\var(\A)$. The premises of the rule allow us to assume that $\X\seq \Y,\D\wto\C$ and $\X\seq \Y,\E\wto\D$ are provable. Using point 1 of Lemma \ref{lm:relKDAI_provable_seq}, we get: 
	\begin{prooftree}
		\AxiomC{\vdots}
		\noLine
		\UnaryInfC{$\X\seq\Y,\D\wto\C$}
		\AxiomC{\vdots}
		\noLine
		\UnaryInfC{$\D\wto\C,\X\seq\Y,(\D,\C)$}
		\LeftLabel{(\texttt{Cut})}
		\BinaryInfC{$\X\seq\Y,(\D,\C)$}
	\end{prooftree}
	and
	\begin{prooftree}
		\AxiomC{\vdots}
		\noLine
		\UnaryInfC{$\X\seq\Y,\E\wto\D$}
		\AxiomC{\vdots}
		\noLine
		\UnaryInfC{$\E\wto\D,\X\seq\Y,(\E,\D)$}
		\LeftLabel{(\texttt{Cut})}
		\BinaryInfC{$\X\seq\Y,(\E,\D)$}
	\end{prooftree}
	We obtain the tree:
	\begin{prooftree}
		\AxiomC{\vdots}
		\noLine
		\UnaryInfC{$\X \seq \Y,(\E,\D)$}
		\AxiomC{\vdots}
		\noLine
		\UnaryInfC{$\X \seq \Y,(\D,\C)$}
		\LeftLabel{($\seq\texttt{Tra}$)}
		\BinaryInfC{$\X \seq \Y,(\E,\C)$}
	\end{prooftree}
	Adding the assumptions on variables through Lemma \ref{lm:relK_inclusion_in_syntax} we conclude:
	\begin{prooftree}
        \def\defaultHypSeparation{\hskip 4pt}
	    \small
		\AxiomC{\vdots}
		\noLine
		\UnaryInfC{$\A,\X \seq \Y,\B$}
		
		\AxiomC{\vdots}
		\noLine
		\UnaryInfC{$\X \seq \Y,(\A,\E)$}
		\AxiomC{\vdots}
		\noLine
		\UnaryInfC{$\X \seq \Y,(\E,\C)$}
		\LeftLabel{($\seq\texttt{Tra}$)}
		\BinaryInfC{$\X \seq \Y,(\A,\C)$}
		\AxiomC{\vdots}
		\noLine
		\UnaryInfC{$\X \seq \Y,(\C,\B)$}
		\LeftLabel{($\seq\texttt{Tra}$)}
		\BinaryInfC{$\X \seq \Y,(\A,\B)$}
		
		\LeftLabel{\textbf{rel}:($\seq\,\wto$)}
		\BinaryInfC{$\A\wto\B,\X \seq \Y$}
	\end{prooftree}
	
	For \textbf{K}:($\seq\,\wto\!\texttt{3}$), let $\var(\B)\subseteq\var(\C)\cup\var(\D)$, that is $\var(\B)\subseteq\var(\C\ast\D)$. We apply a reasoning similar to the previous rule, using two of its premises together with point 1 of Lemma \ref{lm:relKDAI_provable_seq}: 
	\begin{prooftree}
		\AxiomC{\vdots}
		\noLine
		\UnaryInfC{$\X\seq\Y,\A\wto\C$}
		\AxiomC{\vdots}
		\noLine
		\UnaryInfC{$\A\wto\C,\X\seq\Y,(\A,\C)$}
		\LeftLabel{(\texttt{Cut})}
		\BinaryInfC{$\X\seq\Y,(\A,\C)$}
	\end{prooftree}
	and
	\begin{prooftree}
		\AxiomC{\vdots}
		\noLine
		\UnaryInfC{$\X\seq\Y,\A\wto\D$}
		\AxiomC{\vdots}
		\noLine
		\UnaryInfC{$\A\wto\D,\X\seq\Y,(\A,\D)$}
		\LeftLabel{(\texttt{Cut})}
		\BinaryInfC{$\X\seq\Y,(\A,\D)$}
	\end{prooftree}
	
	Using Lemma \ref{lm:relK_inclusion_in_syntax} on the hypothesis on variables, we obtain:
	\begin{prooftree}
		\AxiomC{\vdots}
		\noLine
		\UnaryInfC{$\X \seq \Y,(\A,\C)$}
		\AxiomC{\vdots}
		\noLine
		\UnaryInfC{$\X \seq \Y,(\A,\D)$}
		\LeftLabel{($\seq\!\texttt{rel}\ast$)}
		\BinaryInfC{$\X \seq \Y,(\A,\C\ast\D)$}
		\AxiomC{\vdots}
		\noLine
		\UnaryInfC{$\X \seq \Y,(\C\ast\D,\B)$}
		\LeftLabel{($\seq\texttt{Tra}$)}
		\BinaryInfC{$\X \seq \Y,(\A,\B)$}
	\end{prooftree}
	Since $\A,\X\seq \Y,\B$ is assumed to be provable, an application of \textbf{rel}:($\seq\,\wto$) concludes the proof.
\end{proof}

We can finally prove that $\relKDAI$ is adequate with respect to the class of $\DAI_1$-models.
\begin{tw}\label{th.:relDAI_completeness}
	For every $\X,\Y\in\powerset_{\sf fin}(\relEx)$, $\vdash_{\relKDAI}\X\seq\Y$ iff $\X\models_{\DAI_1}\Y$.
\end{tw}
\begin{proof}
	Suppose $\vdash_{\relKDAI}\X\seq\Y$. Soundness is straightforward to check, which yields $\X\models_{\DAI_1}\Y$. For completeness, assume $\X\models_{\DAI_1}\Y$. By Lemma \ref{lm:eq_DAI_DAI1}, every $\DAI$-model can be equivalently turned in a $\DAI_1$-model and vice versa, hence $\tau[\X]\models_{\DAI}\tau[\Y]$, where $\tau$ is the translation defined in the mentioned lemma. By Theorem \ref{th:KDAI_completeness}, $\vdash_{\KDAI}\tau[\X]\seq\tau[\Y]$, hence by Lemma \ref{lm:KDAI_implies_RelDAI} we have $\vdash_{\relKDAI}\tau[\X]\seq\tau[\Y]$.
	
	At last, we need to prove that $\vdash_{\relKDAI}\tau[\X]\seq\tau[\Y]$ implies $\vdash_{\relKDAI}\X\seq\Y$. By the definition of $\tau$, $\tau(\A)=\A$ for $\A\in\For$, so the only interesting case is when $(\A,\B)\in\Rel$ occurs in the sequent $\X\seq\Y$. By Lemma \ref{lm:relKDAI_provable_seq}, $(\A,\B),\X\seq\Y,\A\wto(\B\wto\B)$ and $\A\wto(\B\wto\B),\X\seq\Y,(\A,\B)$ are provable in $\relKDAI$, therefore since (\texttt{Cut}) is admissible it follows that $(\A,\B)$ and $\A\wto(\B\wto\B)=\tau((\A,\B))$ are interderivable in whatever side of a sequent they occur. Then $\tau[\X]\seq\tau[\Y]$ is provable iff $\X\seq\Y$ is, hence $\vdash_{\relKDAI}\X\seq\Y$.
\end{proof}

\subsection{Adequacy of $\labKDAI$}

By $\DAI_2$-models, we mean the content assignment models for the language $\labEx$, which are models that behave according to the semantic clauses described in Subsection \ref{sub:labKDAI} about $\labKDAI$. Such models are tuples of the form $\langle\ev,U,\iv,f\rangle$, for $f\colon\mathbb{N}\to U$, that can evaluate labelled formulas $(\A,l)$. Notice that in this subsection we work with content assignment models instead of relating ones, since the former are more suitable for the proof techniques involved; nonetheless, the two semantics are equivalent (see \cite{RE1990,MK2021}).

The completeness proof will not be operated by constructing a canonical model but rather by going through the completeness of $\KDAI$, following the main strategy employed in Theorem \ref{th.:relDAI_completeness} for $\relKDAI$ (with important exceptions). The first exception to account for is that the translation used in Lemma \ref{lm:eq_DAI_DAI1} cannot be replicated as such. Instead, we encode the information of labelled formulas by associating to each label occurring in a sequent a finite schema of formulas that expresses content dependencies. In the following proof, we show how to obtain a $\DAI_2$-lab-countermodel from a $\DAI$-lab-countermodel, which is done by adding new points to the universe of contents in such a way as to not interfere with the previous inclusions while, at the same time satisfying precisely the intended labels.

\begin{lm}\label{lm:trans_DAI2_DAI}
For every $\X,\Y\in\powerset_{\sf fin}(\labEx)$, let us rewrite a sequent $\Gamma\seq\Delta$ as $F_{\Gamma},L_{\Gamma}\seq F_{\Delta},L_{\Delta}$, with $F_{\Gamma}\cup L_{\Gamma}=\Gamma,F_{\Delta}\cup L_{\Delta}=\Delta$, $F_{\Gamma},F_{\Delta}\subset\For$ and $L_{\Gamma},L_{\Delta}\subset\Lab$. For $X\in\{L_\Gamma,L_\Delta\}$ and $l\in\mathbb{N}$, let $P(X,l)=\{\A:(\A,l)\in X\}$. When $P(L_\Delta,l)\neq\emptyset$, define $\C_l=\bigwedge P(L_\Delta,l)$. Put 
$$C_{\Gamma,\Delta}=\{\C_l\wto(\A\wto\A):\A\in P(L_\Gamma,l)\text{ and }P(L_\Delta,l)\neq\emptyset\}.$$
For every $\X,\Y\in\powerset_{\sf fin}(\labEx)$, $F_{\Gamma},L_{\Gamma}\models_{\DAI_2} F_{\Delta},L_{\Delta}$ implies $F_{\Gamma}\models_{\DAI} F_{\Delta},C_{\Gamma,\Delta}$.
\end{lm}
\begin{proof}
We proceed by contraposition. Let $\M=\langle\ev,U,\iv\rangle$ be a $\DAI$-lab-countermodel for $F_{\Gamma}\seq F_{\Delta},C_{\Gamma,\Delta}$. For each label $l$ occurring in $L_{\Gamma}$ or $F_{\Delta},L_{\Delta}$, define $S_l=\{p\in \var(F_{\Gamma}\cup F_{\Delta}\cup C_{\Gamma,\Delta}):c(p)\nsubseteq c(\C_l)\}$ when $P(L_\Delta,l)\neq\emptyset$, otherwise $S_l=\Var$.

Consider the $\DAI_2$-lab-model $\M_2=\langle\ev,U',\iv',f\rangle$, with $U'$ obtained from $U$ by adding for each label $l$ occurring in $\Gamma\seq\Delta$ a new point $x_l\notin U$, while $c'(p)=c(p)\cup\{x_l:p\in S_l\}$ for $p\in\Var$. Finally $f(l)=x_l$.

By induction on the complexity of formulas we prove that $\M_2$ satisfies precisely the same formulas of $F_\Gamma\cup F_\Delta$ as $\M$. The only non-trivial case is that of implication. For that, we just need to show that $c'(\A)\subseteq c'(\B)$ iff $c(\A)\subseteq c(\B)$. The left-to-right direction is obvious, for the other one suppose $c(\A)\subseteq c(\B)$ and $x\in c'(\A)$. The only interesting case is when $x$ is a new point of the form $x_l$ added to $U$. Suppose $x_l\in c'(\A)$, which implies by definition of $c'(\A)$ that there is $q\in\var(\A)$ such that $q\in S_l$, that is $c(q)\nsubseteq c(\C_l)$. Since $c(\A)\subseteq c(\B)$, also $c(q)\subseteq c(\B)$, hence $c(\B)\nsubseteq c(\C_l)$, therefore there must be $r\in\var(\B)$ such that $c(r)\nsubseteq c(\C_l)$, which implies $r\in S_l$, thus $x_l\in c'(\B)$.

For labelled formulas, we are left to prove that $\M_2$ satisfies all $L_\Gamma$ and falsifies all $L_\Delta$. Suppose $(\A,l)\in L_\Gamma$. If $L_\Delta\neq\emptyset$, then $\C_l\wto(\A\wto\A)\in C_{\Gamma,\Delta}$, hence by assumption $\M\not\models\C_l\wto(\A\wto\A)$, that is $c(\A)\nsubseteq c(\C_l)$. So for some $q\in\var(\A),c(q)\nsubseteq c(\C_l)$, therefore using the definitions $q\in S_l$ and $f(l)=x_l\in c(q)\subseteq c'(\A)$, then $\M_2\models(\A,l)$. If $L_\Delta\neq\emptyset$ then $S_l=\Var$, which gives us the wanted result.

Next suppose $(\A,l)\in L_\Delta$, hence $\A$ is a conjunct of $\C_l$, therefore $c(\A)\subseteq c(\C_l)$. It follows that for all $p\in\var(\A),c(p)\subseteq c(\C_l)$, hence $\var(\A)\cap S_l=\emptyset$. Thus $f(l)=x_l\notin c'(p)$ for all $p\in\var(\A)$, hence by the definition of $c$ it follows that $x_l\notin\bigcup\limits_{p\in\var(\A)} c'(p)=c'(\A)$, so $\M_2\not\models(\A,l)$. We conclude that $\M_2$ is the desired countermodel.
\end{proof}

The next lemma informally states that the validity of a sequents in $\DAI_2$ cannot be guaranteed by labelled formulas appearing only on one side of the sequent. Excluding the case of occurrences of labelled formulas on a single side will be crucial for the main adequacy theorem.

\begin{lm}\label{lm:DAI2_labels_on_two_sides}
	Let $\X,\Y\in\powerset_{\sf fin}(\labEx)$ and $l\in\mathbb{N}$ be a label not occurring in $\Gamma\seq\Delta$, and let $\Sigma_l$ be a set of labelled formulas all labelled with $l$. If $\Sigma_l,\Gamma\models_{\DAI_2}\Delta$ or $\Gamma\models_{\DAI_2}\Delta,\Sigma_l$ then $\Gamma\models_{\DAI_2}\Delta$.
\end{lm}
\begin{proof}
	Suppose $\X\models_{\DAI_2}\Y,\Sigma_l$ but $\X\not\models_{\DAI_2}\Y$, then there exists a countermodel $\M=\langle\ev,U,\iv,f\rangle$ such that $\M\models\X$ and $\M\not\models\Y$. Consider the model $\M'=\langle\ev,U',\iv,f'\rangle$, with $U'=U\cup\{x\}$ and $f'$ differs from $f$ only for $f'(l)=x$. Clearly still $\M'\models\X$ and $\M'\not\models\Y$, since the change of the assignment of $l$ by $f'$ cannot alter the valuation of $\X,\Y$, since $l$ doesn't occur there. Since $x\notin U,\M'\not\models(\A,l)$ for all $(\A,l)\in\Sigma_l$, therefore this model witnesses $\X\not\models_{\DAI_2}\Y,\Sigma_l$, contradicting the assumption.
	
	Next suppose $\Sigma_l,\X\models_{\DAI_2}\Y$ but $\X\not\models_{\DAI_2}\Y$, then again there exists a countermodel $\M=\langle\ev,U,\iv,f\rangle$ such that $\M\models\X$ and $\M\not\models\Y$. Consider the model $\M'=\langle\ev,U',\iv',f'\rangle$, with $U'=U\cup\{x\}$, $c'(p)=c(p)\cup\{x\}$ for all $p\in\Var$ and $f'$ differs from $f$ only for $f'(l)=x$. Despite the content assignment function has been changed, the new model still evaluates in the same way all the formulas in $\X,\Y$, in fact the only formulas that could be affected by $c'$ are those containing $\wto$. Observe that now for each formula $\A\in\For,x\in c'(\A)$, then since we added a point to the content of all formulas the only possible change could be $\A,\B\in\For,c(\B)\nsubseteq c(\A)$ but $c'(\B)\subseteq c'(\A)$, which might alter the value of $\A\wto\B$. But this cannot happen, since if $c(\B)\nsubseteq c(\A)$ there is $y\in U$ such that $y\in c(\B)\subset c'(\B)$ and $y\in c(\A)\subset c'(\A)$, therefore $c'(\B)\nsubseteq c'(\A)$. It follows that $\M'\models\X$ and $\M'\not\models\Y$. By definition $f'(l)=x\in c(\A)$ for all $\A\in\For$, hence $\M'\models\Sigma_l$, therefore this model witnesses $\Sigma_l,\X\not\models_{\DAI_2}\Y$, contradicting the assumption.
\end{proof}

\begin{lm}\label{lm:labK_inclusion_in_syntax}
For every $\A,\B\in\For$, $\var(\B)\subseteq\var(\A)$ only if for every $l\in\mathbb{N}$, $\vdash_{\labKDAI}(\B,l),\X\seq\Y,(\A,l)$.
\end{lm}
\begin{proof}
	Let $\var(\B)=\{p_{1},\ldots, p_{n}\}\subseteq \{p_{1},\ldots, p_{n},\ldots,p_{m}\}=\var(\A)$. Then by multiple applications of rules ($\seq \texttt{rel}\neg$), ($\seq \texttt{rel}\ast$), ($\seq \neg\texttt{rel}$), ($\seq \ast\texttt{rel}$) we obtain: 
	
	{\scriptsize
		\begin{prooftree}
			\AxiomC{\hspace{1.5cm}$(p_{1},l),\X\seq\Y,(p_{1},l),\ldots,(p_{m},l)\hspace{0.25cm}\ldots\hspace{0.25cm}(p_{n},l),\X\seq\Y,(p_{1},l),\ldots,(p_{n},l),\ldots,(p_{m},l)$}
			\noLine
			\UnaryInfC{\vdots}
			\noLine
			\UnaryInfC{$(\B,l),\X\seq\Y,(p_{n},l),\ldots,(p_{n},l),\ldots,(p_{m},l)$}
			\noLine
			\UnaryInfC{\vdots}
			\noLine
			\UnaryInfC{$(\B,l),\X\seq\Y,(\A,l)$}
		\end{prooftree}
	}
\end{proof}

\begin{lm}\label{lm:KDAI_implies_LabDAI}
For every $\X,\Y\in\powerset_{\sf fin}(\For)$, $\vdash_{\KDAI}\X\seq\Y$ implies $\vdash_{\labKDAI}\X\seq\Y$.
\end{lm}

\begin{proof}
	As in Lemma \ref{lm:KDAI_implies_RelDAI}, in this proof we compare the two calculi which possess homonymous rules. In order to avoid any ambiguity, we adopt the convention that if (\texttt{rule}) is a rule with the same name in both systems, by \textbf{K}:(\texttt{rule}) we denote the rule in $\KDAI$, while by \textbf{lab}:(\texttt{rule}) we denote the rule in $\labKDAI$.
	
	In order to prove that all the rules of $\KDAI$ are admissible in $\labKDAI$, the only interesting cases to consider are those for $\wto$. \textbf{K}:($\wto\,\seq$) is just \textbf{lab}:($\wto\,\seq\texttt{1}$), while \textbf{K}:($\seq\,\wto\texttt{1}$) follows from Lemma \ref{lm:labK_inclusion_in_syntax} using \textbf{lab}:($\seq\,\wto$). 
		
	For \textbf{K}:($\seq\,\wto\texttt{2}$), since we can use the proof of $\A,\X\seq \Y,\psi$ we only need to prove $(\B,l),\X\seq\Y,(\A,l)$, then the application of \textbf{lab}:($\seq\,\wto$) delivers the result. We assume $\var(\B)\subseteq\var(\C)$ and $\var(\E)\subseteq\var(\A)$, thus we can apply Lemma \ref{lm:labK_inclusion_in_syntax}. We also apply the following proof:
	\begin{prooftree}
		\AxiomC{$(\B^{\prime},l),\X\seq\Y,(\A^{\prime},l),(\B^{\prime},l)$}
		\AxiomC{$(\A^{\prime},l),(\B^{\prime},l),\X\seq\Y,(\A^{\prime},l)$}
        \LeftLabel{($\wto\,\seq$)}
		\BinaryInfC{$\A^{\prime}\wto\B^{\prime},(\B^{\prime},l),\X\seq\Y,(\A^{\prime},l)$}
	\end{prooftree}
	Let $l\in\mathbb{N}$ be fresh and not appearing in $\X,\Y$. Consider the following derivation $\mathcal{D}$:
	{
		\begin{prooftree}
            \def\defaultHypSeparation{\hskip 4pt}
            \scriptsize
			\AxiomC{\vdots}
			\noLine
			\UnaryInfC{$\X\seq\Y,\D\wto\C$}
			\AxiomC{\vdots}
			\noLine
			\UnaryInfC{$\D\wto\C,(\C,l),\X\seq\Y,(\D,l)$}
            \LeftLabel{(\texttt{Cut})}
			\BinaryInfC{$(\C,l),\X\seq\Y,(\D,l)$}
			\AxiomC{\vdots}
			\noLine
			\UnaryInfC{$\X\seq\Y,\E\wto\D$}
			\AxiomC{\vdots}
			\noLine
			\UnaryInfC{$\E\wto\D,(\D,l),\X\seq\Y,(\E,l)$}
            \LeftLabel{(\texttt{Cut})}
			\BinaryInfC{$(\D,l),\X\seq\Y,(\E,l)$}
            \LeftLabel{(\texttt{Cut})}
			\BinaryInfC{$(\C,l),\X\seq\Y,(\E,l)$}
		\end{prooftree}
	}
	Then we obtain:
	\begin{prooftree}
		\AxiomC{\vdots}
		\noLine
		\UnaryInfC{$(\B,l),\X\seq\Y,(\C,l)$}
		\AxiomC{$\mathcal{D}$}
		\AxiomC{\vdots}
		\noLine
		\UnaryInfC{$(\E,l),\X\seq\Y,(\A,l)$}
        \LeftLabel{(\texttt{Cut})}
		\BinaryInfC{$(\C,l),\X\seq\Y,(\A,l)$}
        \LeftLabel{(\texttt{Cut})}
		\BinaryInfC{$(\B,l),\X\seq\Y,(\A,l)$}
	\end{prooftree}
	
	For ($\seq\,\wto\texttt{3}$), as well we only need to prove $(\B,l),\X\seq\Y,(\A,l)$. We assume that $\var(\B)\subseteq\var(\C)\cup\var(\D)=\var(\C\ast\D)$. Using Lemma \ref{lm:labK_inclusion_in_syntax}, we obtain the following derivation $\mathcal{D}$, with a fresh label $l\in\mathbb{N}$ not appearing in $\X,\Y$:
	\begin{prooftree}
    	\def\defaultHypSeparation{\hskip 4pt}
	    \scriptsize
		\AxiomC{\vdots}
		\noLine
		\UnaryInfC{$\X\seq\Y,\A\wto\C$}
		\AxiomC{\vdots}
		\noLine
		\UnaryInfC{$\A\wto\C,(\C,l),\X\seq\Y,(\A,l)$}
        \LeftLabel{(\texttt{Cut})}
		\BinaryInfC{$(\C,l),\X\seq\Y,(\A,l)$}
		
		\AxiomC{\vdots}
		\noLine
		\UnaryInfC{$\X\seq\Y,\A\wto\D$}
		\AxiomC{\vdots}
		\noLine
		\UnaryInfC{$\A\wto\D,(\D,l),\X\seq\Y,(\A,l)$}
        \LeftLabel{(\texttt{Cut})}
		\BinaryInfC{$(\D,l),\X\seq\Y,(\A,l)$}
        \LeftLabel{($\texttt{lab}\ast\!\seq$)}
		\BinaryInfC{$(\C\ast\D,l),\X\seq\Y,(\A,l)$}
	\end{prooftree}
	Hence, we obtain:
	\begin{prooftree}
		\AxiomC{\vdots}
		\noLine
		\UnaryInfC{$(\B,l),\X\seq\Y,(\C\ast\D,l)$}
		\AxiomC{$\mathcal{D}$}
        \LeftLabel{(\texttt{Cut})}
		\BinaryInfC{$(\B,l),\X\seq\Y,(\A,l)$}
	\end{prooftree}
\end{proof}

We have all the items needed for the adequacy of $\labKDAI$ with respect to the class of $\DAI_2$-models.

\begin{tw}
For every $\X,\Y\in\powerset_{\sf fin}(\labEx)$,	$\vdash_{\labKDAI}\X\seq\Y$ iff $\X\models_{\DAI_2}\Y$.
\end{tw}

\begin{proof}
	Soundness is straightforward to check. For completeness, suppose $\Gamma\models_{\DAI_2}\Delta$. Lemma \ref{lm:DAI2_labels_on_two_sides} allow us to assume without loss of generality that $\Gamma\seq\Delta$ contains no occurrences of a certain label only on a single side of the sequent (if it does, we can prove the claim for a valid sequent without such occurrences and then apply weakening). 
	
	Let us employ the notational convention of Lemma \ref{lm:trans_DAI2_DAI} and rewrite $\Gamma\seq\Delta$ as $F_{\Gamma},L_{\Gamma}\seq F_{\Delta},L_{\Delta}$; using that lemma, from $F_{\Gamma},L_{\Gamma}\models_{\DAI_2} F_{\Delta},L_{\Delta}$ we obtain $F_{\Gamma}\models_{\DAI} F_{\Delta},C_{\Gamma,\Delta}$. By completeness of $\KDAI$ (Theorem \ref{th:KDAI_completeness}), $\vdash_{\KDAI}F_{\Gamma}\seq F_{\Delta},C_{\Gamma,\Delta}$, which by Lemma \ref{lm:KDAI_implies_LabDAI} implies $\vdash_{\labKDAI}F_{\Gamma}\seq F_{\Delta},C_{\Gamma,\Delta}$.
	
	If $C_{\Gamma,\Delta}=\emptyset$ then $L_{\Delta}=\emptyset$, which by the assumption on the occurrences of labels on both sides of the sequent yields $L_{\Gamma}=\emptyset$, hence the starting sequent was $F_{\Gamma}\seq F_{\Delta}$, delivering the result. If $C_{\Gamma,\Delta}\neq\emptyset$, take any $\C_l\wto(\A\wto\A)\in C_{\Gamma,\Delta}$. Consider the following two operations:
	\begin{itemize}
		\item[(a)] If $\C_l\wto(\A\wto\A)\in F_\Delta$ and either $(\A,l)\notin L_\Gamma$ or for all conjuncts $\B$ of $\C_l,(\B,l)\notin L_\Delta$, then by removing $\C_l\wto(\A\wto\A)$ from $C_{\Gamma,\Delta}$ we obtain the set-theoretically identical sequent $F_{\Gamma}\seq F_{\Delta},C_{\Gamma,\Delta}/\{\C_l\wto(\A\wto\A)\}$ which is clearly still derivable in $\labKDAI$.
		
		\item[(b)] Otherwise, $\C_l\wto(\A\wto\A)$ has been obtained from the occurrences of $(\A,l)\in L_\Gamma$ and $(\B,l)\in L_\Delta$ for each $\B$ conjunct of $\C_l$ in the starting sequent $\Gamma\seq\Delta$. Consider the derivable sequent $\A\wto(\B\wto\B),(\B,l)\seq(\A,l)$ (easily obtained using ($\wto\,\seq\!\texttt{2}$) and ($\seq\,\wto\!\texttt{lab}$)), then we can perform the cut:
        \vspace{-0.75cm}
		\begin{prooftree}
			\def\defaultHypSeparation{\hskip 4pt}
	    	\footnotesize
			\AxiomC{\vdots}
			\noLine
			\UnaryInfC{$F_\Gamma\seq F_\Delta,C_{\Gamma,\Delta}/\{\C_l\wto(\A\wto\A)\},\C_l\wto(\A\wto\A)$}
			\AxiomC{\vdots}
			\noLine
			\UnaryInfC{$\C_l\wto(\A\wto\A),(\A,l)\seq(\A,l)$}
			\LeftLabel{\scriptsize (\texttt{Cut})}
			\BinaryInfC{$F_\Gamma,(\A,l)\seq F_\Delta,C_{\Gamma,\Delta}/\{\C_l\wto(\A\wto\A)\},(\C_l,l)$}
		\end{prooftree}
		Next we apply cut on $F_\Gamma,(\A,l)\seq F_\Delta,C_{\Gamma,\Delta}/\{\C_l\wto(\A\wto\A)\},(\C_l,l)$ taking $(\C_l,l)$ as cut formula and using $(\A\land\B,l)\seq(\A,l),(\B,l)$ (derivable in a single step using ($\seq\!\neg\texttt{lab}$)). Iterating this procedure we keep extracting the conjuncts composing $\C_l$ up to the when precisely all conjuncts $\B_i\in P(L_\Delta,l)$ of $\C_l=\B_1\land\dots\land\B_n$ appear on the right side of the sequent as ($\B_i,l$). That is:
        \begin{prooftree}
         \def\defaultHypSeparation{\hskip 4pt}
	    	\scriptsize
			\AxiomC{$\mathcal{D}_{1}$}
			\AxiomC{\vdots}
			\noLine
			\UnaryInfC{$(\B_1\land\B_2\land\dots\land\B_n,l)\seq(\B_2\land\dots\land\B_n,l),(\B_1,l)$}
			\LeftLabel{\scriptsize(\texttt{Cut})}
			\BinaryInfC{$F_\Gamma,(\A,l)\seq F_\Delta,C_{\Gamma,\Delta}/\{\C_l\wto(\A\wto\A)\},(\B_2\land\dots\land\B_n,l),(\B_1,l)$}
			\noLine
			\UnaryInfC{\vdots}
			\end{prooftree}
			\vspace{-1cm}
			\begin{prooftree}
		      \def\defaultHypSeparation{\hskip 2pt}
	    	\scriptsize
			\AxiomC{$F_\Gamma,(\A,l)\seq F_\Delta,C_{\Gamma,\Delta}/\{\C_l\wto(\A\wto\A)\},(\B_{n-1}\land\B_n,l),(\B_1,l),\dots,(\B_{n-2},l)$}
			\AxiomC{$\mathcal{D}_{2}$}
			\LeftLabel{\scriptsize(\texttt{Cut})}
			\BinaryInfC{$F_\Gamma,(\A,l)\seq F_\Delta,C_{\Gamma,\Delta}/\{\C_l\wto(\A\wto\A)\},(\B_1,l),\dots,(\B_{n-1},l),(\B_n,l)$}
		\end{prooftree}
        where $\mathcal{D}_{1},\mathcal{D}_{2}$ are as follows, respectively:
        \vspace{-0.25cm}
        \begin{prooftree}
        \AxiomC{\vdots}
			\noLine
			\UnaryInfC{$F_\Gamma,(\A,l)\seq F_\Delta,C_{\Gamma,\Delta}/\{\C_l\wto(\A\wto\A)\},(\B_1\land\B_2\land\dots\land\B_n,l)$}
        \end{prooftree}
        and
        \vspace{-0.25cm}
        \begin{prooftree}
        \AxiomC{\vdots}
		\noLine
		\UnaryInfC{$(\B_{n-1}\land\B_n,l)\seq(\B_{n-1},l),(\B_n,l)$}
        \end{prooftree}
	\end{itemize}
	The iterated application of steps (a-b) will empty $C_{\Gamma,\Delta}$ in a finite number of steps while producing derivable sequents, eventually rebuilding the starting sequent $F_{\Gamma},L_{\Gamma}\seq F_{\Delta},L_{\Delta}$, which is therefore derivable in $\labKDAI$.
\end{proof}

\section{Decidability}

In this section, we present a proof of the decidability of $\DAI$ based on the notion of a proof tree and the construction of a canonical model from a non-axiomatic leaf.

\subsection{System $\labKDAIprime$}

In order to prove the main result, we need to modify the labelled sequent system $\labKDAI$. Let us see why such a modification is required. Consider the following part of a derivation:

\begin{prooftree}
        \AxiomC{$(p_{4},1)\seq(p_{1},1),(p_{2},1),(p_{3},1),p_{1}$}
        \noLine
        {\def\extraVskip{-0.1pt}%
        \UnaryInfC{$\vdots$}%
        \noLine
        \UnaryInfC{}
        \noLine
        \UnaryInfC{}
        \noLine
        \UnaryInfC{}
        \noLine
        \UnaryInfC{}
        }
        \LeftLabel{($\seq\!\ast\texttt{lab}$)}
        \UnaryInfC{$(p_{4},1)\seq(\neg p_{1}\wedge (p_{2}\wedge p_{3}),1),p_{1}$}
        \AxiomC{$\vdots$}
        \LeftLabel{($\seq\!\wedge$)}
        \BinaryInfC{$(p_{4},1)\seq(\neg p_{1}\wedge (p_{2}\wedge p_{3}),1),(p_{1}\wedge p_{2})$}
        \AxiomC{$\vdots$}
        \LeftLabel{($\seq\,\wto$)}
        \BinaryInfC{$\seq((\neg p_{1}\wedge (p_{2}\wedge p_{3}))\wto p_{4}),(p_{1}\wedge p_{2})$}
        \AxiomC{$\vdots$}
    \LeftLabel{($\wto\,\seq\!\texttt{1}$)}
    \BinaryInfC{$((p_{1}\wedge p_{2})\wto (p_{2}\wedge p_{4}))\seq((\neg p_{1}\wedge (p_{2}\wedge p_{3}))\wto p_{4})$}
    \AxiomC{$\vdots$}
    \LeftLabel{($\seq\,\wto$)}
\BinaryInfC{$\seq((p_{1}\wedge p_{2})\wto (p_{2}\wedge p_{4}))\wto((\neg p_{1}\wedge (p_{2}\wedge p_{3}))\wto p_{4})$}
\end{prooftree}
Now, if we consider a leaf on this tree, we can see it contains a non-axiomatic sequent, i.e., a sequent that is not of the form (\texttt{Ax}). But if we tried to define a countermodel $\M=\langle v,U,c\rangle$ using this sequent, then we would receive $v(p_{1})=0$, $U=\{x\}$, and $x\in c(p_{4})$, but $x\notin c(p_{1})\cup c(p_{2})\cup c(p_{3})$. And so $\M\not\models(p_{1}\wedge p_{2})\wto (p_{2}\wedge p_{4})$. Thus, such a model wouldn't be a countermodel for the initial sequent. And it is not surprising, since we know that ($\wto\,\seq\!\texttt{1}$), as well as ($\wto\,\seq\!\texttt{2}$), are not invertible. In order to deal with this issue, we propose to use the so-called Kleene's trick.

We modify the system $\labKDAI$ by replacing rules ($\wto\,\seq\!\texttt{1}$), ($\wto\,\seq\!\texttt{2}$) with the following ones:

\RuleCenter{
\begin{prooftree}
\AxiomC{$\A\wto\B,\X \seq \Y,\A$}
\AxiomC{$\B,\A\wto\B,\X \seq \Y$}
\LeftLabel{($\wto\,\seq\!\texttt{1}^{\prime}$)}
\BinaryInfC{$\A\wto\B,\X \seq \Y$}
\end{prooftree}
}

\bigskip

\RuleCenter{
\begin{prooftree}
\AxiomC{$\A\wto\B,\X \seq \Y,(\B,l)$}
\AxiomC{$(\A,l),\A\wto\B,\X \seq \Y$}
\LeftLabel{($\wto\,\seq\!\texttt{2}^{\prime}$)}
\BinaryInfC{$\A\wto\B,\X \seq \Y$}
\noLine
\UnaryInfC{}
\noLine
\UnaryInfC{where $l$ is arbitrary}
\end{prooftree}
}

\bigskip

\n The labelled system resulting from such a replacement is called $\labKDAIprime$.
%
%
%
%


Of course, ($\wto\,\seq\!\texttt{1}$), ($\wto\,\seq\!\texttt{2}$) are admissible in $\labKDAIprime$, since we can use weakening rules:

\begin{prooftree}
\AxiomC{$\X \seq \Y,\alpha$}
\UnaryInfC{$\A\wto\B,\X \seq \Y,\alpha$}
\AxiomC{$\beta,\X \seq \Y$}
\UnaryInfC{$\beta,\A\wto\B,\X \seq \Y$}
\LeftLabel{($\wto\,\seq\!\texttt{n}^{\prime}$)}
\BinaryInfC{$\A\wto\B,\X \seq \Y$}
\end{prooftree}
where $\texttt{n}=\texttt{1}$, $\alpha=\A$ and $\beta=\B$, or $\texttt{n}=\texttt{2}$, $\alpha=(\B,l)$ and $\beta=(\A,l)$.

But it is also the case that ($\wto\,\seq\!\texttt{1}^{\prime}$), ($\wto\,\seq\!\texttt{2}^{\prime}$) are admissible in $\labKDAI$, since sequents consist of finite sets.  

\begin{prooftree}
\AxiomC{$\A\wto\B,\X \seq \Y,\alpha$}
\AxiomC{$\beta,\A\wto\B,\X \seq \Y$}
\LeftLabel{($\wto\,\seq\!\texttt{n}$)}
\BinaryInfC{$\A\wto\B,\A\wto\B,\X \seq \Y$}
\end{prooftree}
where $\texttt{n}=\texttt{1}$, $\alpha=\A$ and $\beta=\B$, or $\texttt{n}=\texttt{2}$, $\alpha=(\B,l)$ and $\beta=(\A,l)$, and
since $\A\wto\B,\A\wto\B,\X \seq \Y=\A\wto\B,\X \seq \Y$.

We receive the following fact:
\begin{align*}
\vdash_{\labKDAI}\X\seq\Y\text{ iff }\vdash_{\labKDAIprime}\X\seq\Y,
\end{align*}
for every $\X,\Y\in\powerset_{\sf fin}(\labEx)$.
Thus, we can see that our modified labelled system $\labKDAIprime$ is sound and complete with respect to $\DAI$. 

\subsection{Proof tree}

In order to introduce proof trees for the language $\labEx$, we need to extend the notion of atomic sequent as a sequent containing only occurrences of formulas of the form $p$ or $(p,l)$, for $p\in\Var$ and $l\in\Lab$. Then we slightly modify the standard definition of a proof tree for a sequent $S$ (cf. \cite{AI2021}), as follows: 

\begin{enumerate}

\item A one-node tree which consists of $S$ is a proof tree for $S$.

\item If a leaf of a proof tree for $S$ contains $S^{\prime}$ such that it is non-atomic, 
then a tree obtained by appending
a sequent $T$ above $S^{\prime}$ is a proof tree for $S$, provided that $T$ is an instance of the
premise, and $S^{\prime}$ is an instance of the conclusion of some of the one-premise rules.

\item 
If a leaf of a proof tree for $S$ contains $S^{\prime}$ such that it is non-atomic,
then a tree obtained by appending
sequents $T$ and $T^{\prime}$ above $S^{\prime}$ is a proof tree for $S$, provided that $T$ is an instance
of the left premise, $T^{\prime}$ is an instance of the right premise, and $S^{\prime}$ is an instance
of the conclusion of some of the two-premise rules but not left introduction of implication.

\item If a leaf of a proof tree for $S$ contains $S^{\prime}$ such that it contains implication $\A\wto\B$ in the antecedent and there are no nodes $n_{0},n_{1}$ below the leaf containing $T_{0}$, $T_{1}$ such that $T_{1}$ is an instance of the right or left premise, and $T_{0}$ is the instance of the conclusion of left introduction of implication ($\wto\,\seq1^{\prime}$) for $\A\wto\B$,    
then a tree obtained by appending sequents $T$ and $T^{\prime}$ above $S^{\prime}$ is a proof tree for $S$, provided that $T$ is an instance of the left premise, $T^{\prime}$ is an instance of the right premise, and $S^{\prime}$ is an instance of the conclusion of the left introduction of implication ($\wto\,\seq\!\texttt{1}^{\prime}$) for $\A\wto\B$.

\item If a leaf of a proof tree for $S$ contains $S^{\prime}$ such that it contains implication $\A\wto\B$ in the antecedent and there are no nodes $n_{0},n_{1}$ below the leaf containing $T_{0}$, $T_{1}$ such that $T_{1}$ is an instance of the right or left premise with a label $l$ appearing on a node below the leaf, and $T_{0}$ is the instance of the conclusion of left introduction of implication ($\wto\,\seq\!\texttt{2}^{\prime}$) for $\A\wto\B$,    
then a tree obtained by appending sequents $T$ and $T^{\prime}$ above $S^{\prime}$ is a proof tree for $S$, provided that $T$ is an instance of the left premise with a label $l$ appearing on a node below the leaf, $T^{\prime}$ is an instance of the right premise with a label $l$ appearing on a node below the leaf, and $S^{\prime}$ is an instance of the conclusion of the left introduction of implication ($\wto\,\seq\!\texttt{2}^{\prime}$) for $\A\wto\B$.

\item Nothing more is a proof tree for $S$.

\end{enumerate}

Proof trees are finite constructions and can be used to provide a decision procedure for determining whether a given sequent is provable. Of course, there are finitely many completed proof trees for any sequent, since sequents are composed of finite sets. 

Let us observe that:
\begin{enumerate}

\item every proof tree is a derivation in $\labKDAIprime$ but not necessarily in $\labKDAI$,

\item there exist such derivations in $\labKDAI$ and in $\labKDAIprime$ that will not be proof trees.

\end{enumerate}

\n And so, everything we can prove by proof trees is provable in $\labKDAIprime$, and thus also in $\labKDAI$. Our goal is to prove that anything we can prove in $\labKDAIprime$ and $\labKDAI$ is also provable by proof trees. We prove this by showing that when a completed proof tree contains at least one non-axiomatic leaf, we can define a canonical model by means of it that falsifies the initial sequent.

Due to the problems related with implication and the employment of Kleene's tree, we need to modify the notion of completed tree, in order to account for completed trees that contain non-axiomatic leaves which are also non-atomic, precisely because of the possibility of the occurrence of implication on the left side of that sequent.

We define a proof tree as \textit{completed} iff for every leaf of this tree, if $\X\seq\Y$ is on the leaf, then:
\begin{itemize}
\item $\X$ can contain only variables, labelled variables, and 
implications $\A_{1}\wto\B_{1},\ldots,\A_{m}\wto\B_{m}$ such that for every $i\leq m$, there exist nodes $n_{i}^{1},n_{i}^{2}$ and for every label $l$ appearing below the leaf, there exist nodes $n_{i}^{1l},n_{i}^{2l}$ on the tree such that: 
\begin{itemize}

\item $n_{i}^{2}$ is directly above $n_{i}^{1}$, 

\item $n_{i}^{2l}$ is directly above $n_{i}^{1l}$,

\item $n_{i}^{1}$ contains $\A_{i}\wto\B_{i},\X_{i}\seq\Y_{i}$,

\item $n_{i}^{1l}$ contains $\A_{i}\wto\B_{i},\X_{i}^{l}\seq\Y_{i}^{l}$,

\item $n_{i}^{2}$ contains $\A_{i}\wto\B_{i},\X_{i}\seq\Y_{i},\A_{i}$ or $\B_{i},\A_{i}\wto\B_{i},\X_{i}\seq\Y_{i}$, 

\item $n_{i}^{2l}$ contains $\A_{i}\wto\B_{i},\X_{i}^{l}\seq\Y_{i}^{l},(\B_{i},l)$ or $(\A_{i},l),\A_{i}\wto\B_{i},\X_{i}^{l}\seq\Y_{i}^{l}$.  

\end{itemize}

\item $\Y$ can contain only variables and labelled variables. 

\end{itemize}


\subsection{Leaf-canonical model}

Let us consider the sequent $\X\seq\Y$. Suppose that there exists a proof tree with a root containing $\X\seq\Y$ and at least one of its leaves is non-axiomatic. Let $\X_{0}\seq\Y_{0}$ be a non-axiomatic sequent that appears on a leaf of this tree. The \textit{model generated by $\X_{0}$ and $\Y_{0}$} (the \textit{leaf-canonical model}) is a tuple $\M_{0}=\langle v_{0},U_{0},c_{0},f_{0}\rangle$ such that: 
\begin{itemize}
    \item $v_{0}(p)=1$ iff $p\in\X_{0}$, for every $p\in\Var$, 
    \item $U_{0}=\{l:(p,l)\in\X_{0}\cup\Y_{0},\text{ for some }p\in\Var\}$, 
    \item $l\in c_{0}(p)$ iff $(p,l)\in\X_{0}$, for every $p\in\Var$,
    \item $f_{0}={\sf id}_{U_{0}}$.
\end{itemize}

We now present two facts. The first one shows that the non-extensional part of the truth condition for implications that appear in the antecedent of the sequent from a non-axiomatic leaf is satisfied in the leaf-canonical model.

\begin{lm}\label{lm1:decidability}
Let $\X_{0}\seq\Y_{0}$ be a non-axiomatic sequent that appears on a leaf of a completed proof tree, where $\X_{0}=\A_{1}\wto\B_{1},\ldots,\A_{m}\wto\B_{m},\X_{0}^{\prime}$. For every $i\leq m$, $c_{0}(\B_{i})\subseteq c_{0}(\A_{i})$.
\end{lm}

\begin{proof}
Suppose for some $i\leq m$, $c_{0}(\B_i)\not\subseteq c_{0}(\A_i)$. Let $l\in U_{0}$ be such that $l\in c_{0}(\B_i)$ and $l\notin c_{0}(\A_i)$. We take $p^{\B}\in\var(\B_i)$ such that $l\in c_{0}(p^{\B})$. Hence, by the definition of leaf-canonical model, $(p^{\B},l)\in \X_{0}$, so $(p^{\B},l)\notin \Y_{0}$. We also receive that for every $p\in\var(\A_i)$, $l\notin c_{0}(p)$. Let $\var(\A)=\{p_{1}^{\A},\ldots,p_{k}^{\A}\}$. Hence, by the definition of leaf-canonical model, for every $j\leq k$, $(p^{\A}_{j},l)\notin \X_{0}$. 

Since $\A_{i}\wto\B_{i}\in\X_{0}$, by the definition of the completed proof tree, it means that there exist nodes $n_{i}^{1l},n_{i}^{2l}$ below the leaf such that: 
\begin{itemize}

\item $n_{i}^{2l}$ is directly above $n_{i}^{1l}$,

\item $n_{i}^{1l}$ contains $\A_{i}\wto\B_{i},\X_{i}^{l}\seq\Y_{i}^{l}$,

\item $n_{i}^{2l}$ contains $\A_{i}\wto\B_{i},\X_{i}^{l}\seq\Y_{i}^{l},(\B_{i},l)$ or $(\A_{i},l),\A_{i}\wto\B_{i},\X_{i}^{l}\seq\Y_{i}^{l}$.  

\end{itemize}   

Suppose $n_{i}^{2l}$ contains $\A_{i}\wto\B_{i},\X_{i}^{l}\seq\Y_{i}^{l},(\B_{i},l)$. Then, by the definition of the completed proof tree and applications of the rules ($\seq$$\neg\texttt{lab}$) and ($\seq$$\ast\texttt{lab}$), $(p^{\B},l)\in\Y_{0}$, contradicting $(p^{\B},l)\notin\Y_{0}$. 

Suppose $n_{i}^{2l}$ contains $(\A_{i},l),\A_{i}\wto\B_{i},\X_{i}^{l}\seq\Y_{i}^{l}$. Then, by the definition of the completed proof tree and applications of the rules ($\neg$\texttt{lab}$\seq$) and ($\ast$\texttt{lab}$\seq$), there exists some $j\leq k$ such that $(p^{\A}_{j},l)\in\X_{0}$, contradicting $(p^{\A}_{j},l)\notin\X_{0}$. 
\end{proof}

The second fact shows that the leaf-canonical model falsifies the sequent from the root of the proof tree that is not a proof.

\begin{lm}\label{lm2:decidability}
Let $\{\X_{i}\seq\Y_{i}\}_{i\in I}$, where $I=\{0,\ldots,n\}$, be a family of sequents that appear on the branch of the considered completed proof tree from a leaf containg non-axiomatic sequent $\X_{0}\seq\Y_{0}$ to a root containing $\X_{n}\seq\Y_{n}$.
For every formula $\A\in\For$ and for every number $l\in\mathbb{N}$:
\begin{enumerate}
\item $\A\in\bigcup_{i\in I}\X_{i}$ only if $\M_{0}\models\A$,
\item $\A\in\bigcup_{i\in I}\Y_{i}$ only if $\M_{0}\not\models\A$,
\item $(\A,l)\in\bigcup_{i\in I}\X_{i}$ only if $\M_{0}\models(\A,l)$,
\item $(\A,l)\in\bigcup_{i\in I}\Y_{i}$ only if $\M_{0}\not\models(\A,l)$.
\end{enumerate}
\end{lm}

\begin{proof}
We use induction on the complexity of expressions. 

\textit{Base}. By the definition of model generated by $\X_{0}$ and $\Y_{0}$.

\textit{Inductive hypothesis}. Let $m\in\mathbb{N}$. Suppose that for every formula $\A\in\For$ of complexity at most $m$ and for every number $l\in\mathbb{N}$, points 1--4 hold.

\textit{Inductive step}. Let $\A$ be a formula of complexity equal $m+1$. We consider only the case for implication.

Let $\A=\B\wto\C\in\X_{i}$, for some $\B,\C\in\For$. By the definitions of the proof tree and the completed proof tree, there is $j\leq n$ such that $\X_{j}\seq\Y_{j}=\B\wto\C,\X_{j}^{\prime}\seq\Y_{j}^{\prime},\B$ or $\X_{j}\seq\Y_{j}=\C,\B\wto\C,\X_{j}^{\prime}\seq\Y_{j}$. In the first case, by the inductive hypothesis, $\M_{0}\not\models\B$ and in the second case, by the inductive hypothesis, $\M_{0}\models\C$. Moreover, $\B\wto\C\in \X_{0}$. And so, by Lemma \ref{lm1:decidability}, $c_{0}(\C)\subseteq c_{0}(\B)$. Therefore, $\M_{0}\models\A$.

Let $\A=\B\wto\C\in\Y_{i}$, for some $\B,\C\in\For$. By the definitions of the proof tree and the completed proof tree, there is $j\leq n$ such that $\X_{j}\seq\Y_{j}=\B,\X_{j}^{\prime}\seq\Y_{j}^{\prime},\C$ or $\X_{j}\seq\Y_{j}=(\C,l),\X_{j}^{\prime}\seq\Y_{j}^{\prime},(\B,l)$ where $l$ doesn't appear in $\X_{j}^{\prime},\Y_{j}^{\prime}$. In the first case, by the inductive hypothesis, $\M_{0}\models\B$ and $\M_{0}\not\models\C$. In the second case, by the inductive hypothesis, $\M_{0}\models(\C,l)$ and $\M_{0}\not\models(\B,l)$. By the definition of the proof tree, the completed proof tree, and the form of the sequent rules for labelled formulas, $c_{0}(\C)\not\subseteq c_{0}(\B)$. Therefore, $\M_{0}\not\models\A$.

Let $\A=\B\wto\C$, for some $\B,\C\in\For$, and $(\A,l)\in\X_{i}$. By the definitions of the proof tree and the completed proof tree, there is $j\leq n$ such that $\X_{j}\seq\Y_{j}=(\B,l),\X_{j}^{\prime}\seq\Y_{j}$ or $\X_{j}\seq\Y_{j}=(\C,l),\X_{j}^{\prime}\seq\Y_{j}$. In the first case, by the inductive hypothesis, $\M_{0}\models(\B,l)$ and in the second case, by the inductive hypothesis, $\M_{0}\models(\C,l)$. Hence, $l\in c_{0}(\B)$ or $l\in c_{0}(\C)$. In either case, by the definition of union content assignment, $l\in c_{0}(\B\wto\C)$. Therefore, $\M_{0}\models(\A,l)$.

Let $\A=\B\wto\C$, for some $\B,\C\in\For$, and $(\A,l)\in\Y_{i}$. By the definitions of the proof tree and the completed proof tree, there is $j\leq n$ such that $\X_{j}\seq\Y_{j}=\X_{j}\seq\Y_{j}^{\prime},(\B,l)$ and $\X_{j}\seq\Y_{j}=\X_{j}\seq\Y_{j}^{\prime},(\C,l)$. In the first case, by the inductive hypothesis, $\M_{0}\not\models(\B,l)$ and in the second case, by the inductive hypothesis, $\M_{0}\not\models(\C,l)$. Hence, $l\notin c_{0}(\B)$ and $l\notin c_{0}(\C)$. In either case, by the definition of union content assignment, $l\notin c_{0}(\B\wto\C)$. Therefore, $\M_{0}\not\models(\A,l)$.
\end{proof}

\subsection{Main theorem}

We can now prove the main theorem of this section:

\begin{tw}\label{tw:decidability}
For every sequent $S$, we can either provide a proof for $S$ or find a $\DAI$-ca-model $\langle v,U,c\rangle$ such that $\langle v,U,c,{\sf id}_{U}\rangle\not\models S$.   
\end{tw}

\begin{proof}
Let us consider any proof tree for $S$. 

Suppose the tree is not completed. Then, by adapting the usual procedure for appending leaves, starting with the leftmost leaf, we obtain a completed proof tree in finite time.

Suppose the tree is completed. Then either all its leaves contain axiomatic sequents of the form (\texttt{Ax}), or at least one of them contains a non-axiomatic sequent $S_0$. In the first case, we have a proof for $S$. In the second case, by Lemma \ref{lm2:decidability} we can construct the leaf-canonical model $\M_{0}$ for the non-axiomatic sequent $S_0$, which is a countermodel for $S$. 
\end{proof}

Note that by Theorem \ref{tw:decidability}, the completeness of $\labKDAI$ for $\labEx$ is obtained:

\begin{wn}
For every $\X,\Y\in\powerset_{\sf fin}(\labEx)$, if $\X\models_{\DAI}\Y$, then $\allowbreak\vdash_{\labKDAI}\X\seq\Y$.    
\end{wn}

\begin{proof}
Suppose $\not\vdash_{\labKDAI}\X\seq\Y$. Thus, $\not\vdash_{\labKDAIprime}\X\seq\Y$. And hence, there is a completed proof tree such that its root contains $\X\seq\Y$ and at least one of its leaves contains a non axiomatic sequent. By Theorem \ref{tw:decidability}, there is a $\DAI$-ca-model $\langle v,U,c\rangle$ such that $\langle v,U,c,{\sf id}_{U}\rangle\not\models\X\seq\Y$.
\end{proof}

\section{Summary}

In this paper, we have presented three sequent calculi for Dunn-Epstein's logic of demodalised analytic implication ($\DAI$), obtained by demodalising Parry's logic of analytic implication. Each of the three calculi has its own advantages and disadvantages.

The first calculus is inspired by the earliest non-axiomatic proof system for $\DAI$, namely the tableau system proposed by Carnielli. However, it requires a restricted cut rule to be included as a primitive rule, and this rule cannot be eliminated.

The second calculus is inspired by an alternative tableau system for $\DAI$ proposed by Jarmużek and Klonowski. Unlike the first calculus, it does not require cut as a primitive rule. Moreover, a slight modification of this calculus can be used to establish the decidability of $\DAI$.

Both the first and second calculi employ extensions of the language of $\DAI$ with auxiliary expressions: pairs of formulas in the first calculus and labelled formulas in the second.

Our third calculus represents an attempt to formulate a sequent calculus entirely in the language of $\DAI$. However, achieving this requires introducing three right-introduction rules for analytic implication instead of just one.

In the article, we have investigated cut admissibility and established soundness and completeness for all three calculi.

\section*{Acknowledgements}

This research was funded by the National Science Centre, Poland,
under grant number 2025/57/B/HS1/03496.

\bibliographystyle{plainnat}
\bibliography{bib}

\begin{thebibliography}{99}

\bibitem{WC1987}
Carnielli, W. A.,
1987,
``Methods of proof for relatedness and dependence logics'',
\emph{Reports on Mathematical Logic} 21: 35--46.

\bibitem{MD1972}
Dunn, J. M.,
1972,
``A modification of Parry's analytic implication'',
\emph{Notre Dame Journal of Formal Logic} 13(2): 195--205.

\bibitem{LCiVL1991}
Del Cerro, L. F., and V. Lugardon,
1991,
``Sequents for dependence logics'',
\emph{Logique \& Analyse} 133/134: 57--71.

\bibitem{LCiVL1997}
Del Cerro, L. F., and V. 
Lugardon,
1997,
``Quantification and dependence logics'',
pages 179--190 in S. Akama (ed.), \emph{Logic, Language and Computation. Applied Logic Series. Vol. 5}, Springer Science+Business Media: Dordrecht.

\bibitem{RE1979} 
Epstein, R. L.,
1979,
``Relatedness and implication'', 
\emph{Philosophical Studies} 36(2): 137--173.

\bibitem{RE1987}
Epstein, R. L., 
1987, 
``The algebra of dependence logic'', 
\emph{Reports on Mathematical Logic} 21: 19--34.

\bibitem{RE1990} 
Epstein, R. L. (in collaboration with: W. A. Carnielli, I. M. L. D'Ottaviano, S. Krajewski, R. D. Maddux),
1990,
\emph{The semantic foundations of logic. Volume 1: Propositional logics}, 
Springer Science+Business Media.

\bibitem{TMF2017}
Ferguson, T. M., 
2017,
\emph{Meaning and prescription in formal logic. Variations on the propositional logic of William T. Parry}, 
Trends in Logic, vol. 54, Springer.

\bibitem{KF1986}
Fine, K., 
1986,
``Analytic implication'',
\emph{Notre Dame Journal of Formal Logic} 27(2): 169--179.

\bibitem{AI2021} 
Indrzejczak, A.,
2021,
\emph{Sequents and trees. An introduction to the theory and applications of propositional sequent calculi},
Studies in Universal Logic,
Birkh\"auser Cham.

\bibitem{TJiMK2022a} 
Jarmu\.zek, T., and M. Klonowski,
2022a,
``Axiomatization of BLRI determined by limited positive relational properties'', 
\emph{Logic and Logical Philosophy}.

\bibitem{TJiMK2022b}
Jarmu{\.z}ek, T., and M. Klonowski,
2022b,
``Tableaux for logics of content relationship and set-assignment semantics'',
{\em Logica Universalis} 16: 
195--219.

\bibitem{TJiFP2021} 
Jarmu\.zek, T., i F. Paoli,
2021,
``Relating logic and relating semantics. History, philosophical applications and some of technical problems'', 
\emph{Logic and Logical Philosophy} 30(4): 563--577.

\bibitem{MK2026}
Klonowski, M.,
2026,
``Some deductive systems for content relationship logics'',
\emph{Journal of Logic and Computation}.

\bibitem{ALiFPiMPB2019}
Ledda, A., F. Paoli, i M. Pra Baldi, 
2019, 
``Algebraic analysis of demodalised analytic implication'', 
\emph{Journal of Philosophical Logic} 48: 957--979.

\bibitem{MN2002}
Nowak, M., 
2002, 
``Two logics of analytic classical implication'', 
\emph{Logica Trianguli} 6: 25--40.

\bibitem{MN2008}
Nowak, M.,
2008,
``The logic of analytic equivalence'',
\emph{Bulletin of the Section of Logic} 37(3/4): 265--272.

\bibitem{FP2007}
Paoli, F., 
2007, 
``Tautological entailments and their rivals'',
pages 153--175 in J. Y. Béziau, W. A. Carnielli and D. M. Gabbay (eds.), \emph{Handbook of Paraconsistency}, 
College Publications: London.

\bibitem{WTP1968}
Parry, W. T., 
1968,
``The logic of C. I. Lewis'', pages 115--154 in P. A. Schilpp (ed.), \emph{The Philosophy of C. I. Lewis}, The Library of Living Philosophers, vol. 13, Open Court.

\bibitem{WTP1976}
Parry, W. T.,
1976,
``Comparison of entailment theories'', 
\emph{Relevance Logic Newsletter} 1(1): 16--26.

\bibitem{WTP1989}
Parry, W. T.,
1989,
``Analytic implication. Its history, justification and varieties'',
pages 101--118 w J. Norman, R. Sylvan (red.),
\emph{Directions in Relevant Logic},
Kluwer Academic Publishers.

\bibitem{RS2000}
Sylvan, R.,
2000,
``A preliminary western history of sociative logics'',
pages 53--138 in D. Hyde, G. Priest (eds.), 
\emph{Sociative Logics and Their Applications: Essays by the Late Richard Sylvan}, 
Ashgate.

\bibitem{DS2021}
Szmuc, D.,
2021,
``A simple logical matrix and sequent calculus for Parry's logic of analytic implication'',
\emph{Studia Logica} 109(4): 791--828.

\bibitem{AU1973}
Urquhart, A.,
1973,
``A semantical theory of analytic implication'',
\emph{Journal of Philosophical Logic} 2: 212--219.

\bibitem{NZ2024}
Zamperlin, N.,
2025,
``Generalized Epstein semantics for Parry systems'',
\emph{Studia Logica}.

\end{thebibliography}

\end{document}